\documentclass[preprint,12pt]{elsarticle}
\usepackage[T1]{fontenc}

\usepackage{amsmath,amssymb,amsthm,mathtools}
\usepackage{graphicx,float,placeins,microtype,enumitem,booktabs,longtable}
\usepackage[margin=1in]{geometry}
\usepackage[hidelinks]{hyperref}
\graphicspath{{figures/}}
\setlist{nosep}
\newtheorem{theorem}{Theorem}[section]
\newtheorem{lemma}[theorem]{Lemma}
\newtheorem{proposition}[theorem]{Proposition}
\newtheorem{corollary}[theorem]{Corollary}
\newtheorem{conjecture}[theorem]{Conjecture}
\theoremstyle{remark}\newtheorem{remark}[theorem]{Remark}
\newcommand{\D}{\mathbb D}
\newcommand{\DD}{\mathcal D}
\newcommand{\Imag}{\operatorname{Im}}\newcommand{\Ima}{\operatorname{Im}}
\newcommand{\Real}{\operatorname{Re}}\newcommand{\Rea}{\operatorname{Re}}
\numberwithin{equation}{section}
\journal{Journal of Mathematical Analysis and Applications}
\biboptions{numbers,sort&compress}
\newcommand{\rpart}{\operatorname{Re}}
\newcommand{\ipart}{\operatorname{Im}}
\newcommand{\coef}[1]{[y^{#1}]}
\newcommand{\E}{\mathbb E}

\newcommand{\sincarc}{u/\sin u}

\begin{document}\begin{frontmatter}
\title{Boundary modulus monotonicity and sharp parameter classification for terminating hypergeometric polynomials}
\author{J. A. D. Miuran Dencil}
\ead{miurand@uom.lk}
\address{Department of Mathematics, Faculty of Engineering,
University of Moratuwa, Moratuwa, Sri Lanka}

\begin{abstract}
Let $P_{\alpha,n}(z)={}_2F_1(-\alpha,-n;1-\alpha-n;z)$ for $1<\alpha\le2$ and $n\ge1$.
We establish that $\theta\mapsto |P_{\alpha,n}(e^{i\theta})|$ is strictly increasing
on $[0,\pi]$ in every degree. The proof combines a finite recurrence for the
coefficient correlations with a discrete minimum principle. For $n\ge2$,
the translated polynomial $F_{\alpha,n}=P_{\alpha,n}-1$ is univalent and starlike
on the unit disk, but its image need not be circularly symmetric. We give an
exact necessary-and-sufficient criterion for circular symmetry and for the
imaginary-part assertion in Problem~3.1 of Ali, Barnard and Solynin, expressed
as nonnegativity of an explicit Chebyshev polynomial $Q_{\alpha,n}$ on $[-1,1]$.
We classify degrees $2$ through $10$, with algebraic thresholds in odd degrees,
and construct counterexamples in every odd degree near $\alpha=1$. A regularized
beta integral and Mittag--Leffler identities yield supplementary real-variable
and endpoint results, while an explicit region near $\alpha=2$ guarantees the
mapping conditions in every degree. Exact integer arithmetic also certifies
uniqueness and strict ordering of the odd endpoint roots through degree $129$.
The general even-degree positivity argument and the odd-degree threshold argument give the parity-dependent classification. For odd $n\ge3$ the unique threshold $\alpha_n\in(1,5/4)$ is characterized by $Q_{\alpha_n,n}(-1)=0$. The proof combines uniform analytical estimates and finite interval certificates. We derive logarithmic threshold asymptotics and a local limiting profile.
\end{abstract}
\begin{keyword}
hypergeometric polynomial\sep boundary monotonicity\sep coefficient correlation\sep univalence\sep circular symmetry\sep parameter classification
\MSC[2020] 33C05\sep 30C45\sep 30C20
\end{keyword}
\end{frontmatter}

\section{Introduction}
\subsection{Origin of the problem}
Hypergeometric functions connect coefficient inequalities with the geometry of
analytic maps. The order of starlikeness problem was studied by Ruscheweyh
and Singh~\cite{RS86}, while Barnard's account~\cite{Barnard99} explains how
coefficient conjectures and univalence questions lead to terminating
hypergeometric expressions. A recurring feature is that a coefficient of a
generating function can itself be regarded as a polynomial in an auxiliary
complex parameter. Its behaviour on the unit circle is then a geometric
question, rather than only a real-variable coefficient estimate.

In their study of Bohr's phenomenon for wedge-valued analytic functions,
Ali, Barnard and Solynin~\cite{ABS} proposed three assertions concerning
\[
 P_{\alpha,n}(z)={}_2F_1(-\alpha,-n;1-\alpha-n;z),\qquad 1<\alpha\le2.
\]
Problem~3.1 asks for boundary-modulus monotonicity of $P_{\alpha,n}$,
circular symmetry of the image under $P_{\alpha,n}-1$, and positivity of
an imaginary-part quotient. These properties were supported there by numerical
evidence. They must, however, be distinguished: subtracting $1$ preserves
univalence but changes the origin relative to which modulus and circular
symmetry are measured.

\subsection{Related literature and the distinction of parameter regimes}
K\"ustner~\cite{Kustner} studied orders of convexity and starlikeness, as well
as directional convexity, through hypergeometric functions and their ratios.
Sugawa and Wang~\cite{SW17} developed spirallikeness criteria for shifted
hypergeometric functions with complex parameters. These studies explain the
usefulness of logarithmic derivatives, but concern geometric properties
different from monotonicity of the modulus of a terminating polynomial along
a semicircle.

More recent work has refined this geometric programme. Wang~\cite{Wang21}
investigated the order of convexity of shifted Gauss hypergeometric functions.
Her work on zero-balanced functions~\cite{Wang22}, read together with its
corrigendum~\cite{WangCorr}, treats image geometry in a positive-parameter
setting. Sugawa and Wang~\cite{SW24} studied convexity of a ratio of contiguous
hypergeometric functions. The negative terminating parameters in the present
paper require a separate analysis; a positivity or convexity conclusion from
those other parameter ranges cannot be transferred without checking its
hypotheses.

Coefficient structure supplies a second connection. Long, Sugawa and
Wang~\cite{Long22} studied harmonic mappings associated with completely
monotone sequences. Sugawa and Wang~\cite{SWmoment} characterized
hypergeometric generating functions of Hausdorff moment sequences and
derived consequences for universal starlikeness. Their moment framework
motivates attention to coefficient signs. Here, however, it is the finite
\emph{correlation sequence} of the polynomial coefficients that controls the
boundary derivative; the polynomial itself has a negative linear coefficient.
We do not assume that it belongs to a Hausdorff moment class.

Other recent directions include parameter conditions for Gauss functions in
subclasses of analytic functions~\cite{Yildiz20,Bad24}, characterizations for
${}_1F_2$~\cite{Bansal22}, univalence conditions for confluent hypergeometric
functions~\cite{Oros21}, Janowski-type properties of Clausen
functions~\cite{Elu24}, and differential-subordination criteria using
hypergeometric functions~\cite{Swami22}. These papers address related
geometric questions for other normalizations, functions or target classes.
They provide context for parameter classification, rather than a proof of
the particular circular-symmetry condition considered below. Standard
differentiation and differential-equation identities are recorded in
the NIST Digital Library of Mathematical Functions~\cite{DLMF}.

Integral representations provide a further connection. Cot\^irl\u a and
Sz\'asz~\cite{Cotirla24} use a beta-integral method for Brannan's conjecture
in a different parameter range. Our regularization subtracts both the
constant and linear terms because $1<\alpha<2$; their positivity theorem is
not applied outside its hypotheses. The endpoint generating function here
is the classical Mittag--Leffler generating function studied by
Paris~\cite{Paris12}. We use its recurrence with its established normalization,
rather than introducing a new polynomial family.
For circular symmetry and typically real logarithmic derivatives, see
Koczan and Zaprawa~\cite{KZ16}. The criterion below is proved directly for
our negatively normalized translated map, so that its orientation is explicit.

\subsection{Research gap, contributions and organization}
The question addressed here is the status of the three specific assertions
in~\cite[Problem~3.1]{ABS}. General starlikeness and convexity criteria do not
by themselves settle their boundary-modulus and translated-image conditions.
Our contribution is an explicit treatment of this family: a correlation
recurrence proves strict boundary monotonicity in every degree; a derivative
estimate proves closed-disk injectivity; and a finite polynomial criterion
characterizes the two remaining mapping conditions. The criterion yields
complete classifications in degrees two through ten, using elementary
algebra in degrees at most five and finite positivity certificates thereafter. It also gives a
perturbative obstruction in every odd degree near $\alpha=1$.

The literature comparison above identifies the scope of these results; it
is not a claim that every possible later reformulation of the original
problem has been exhausted. The manuscript develops the finite classifications before the general parity arguments. We first establish coefficient
identities and correlation positivity, then prove monotonicity, develop the
mapping criterion, and give exact counterexamples and classifications.
Exact arithmetic also establishes uniqueness and strict ordering of the
odd endpoint roots for $3\le n\le129$; this is an endpoint result, not a
whole-interval classification in those degrees.
The subsequent sections give a regularized integral, real convexity,
endpoint identities, and an explicit all-degree sufficient range. The subsequent parity arguments establish the general classification, endpoint contact and asymptotics, followed by numerical illustrations.
\subsection{Notation and the three proposed assertions}

For $n\in\mathbb N=\{1,2,\ldots\}$ and $1\le\alpha\le2$, define
\begin{equation}\label{eq:defP}
 P_{\alpha,n}(z)=\sum_{j=0}^{n}c_jz^j,
 \qquad c_j=\frac{(-\alpha)_j(-n)_j}{(1-\alpha-n)_j\,j!}.
\end{equation}
Here $(a)_0=1$ and $(a)_j=a(a+1)\cdots(a+j-1)$ for $j\ge1$.
All denominator factors needed in this finite sum are nonzero for
$1<\alpha\le2$. At $\alpha=1$ the polynomial has the continuous finite
interpretation $P_{1,n}=1-z$; no coefficient beyond degree $n$ is used. We use the hypergeometric notation only with this
terminating interpretation at these endpoint parameters.
Write $\D=\{z\in\mathbb C:|z|<1\}$ and $F_{\alpha,n}=P_{\alpha,n}-1$.

In the setting $1<\alpha\le2$ preceding Problem~3.1 of \cite[p.~166]{ABS}, the
three requested assertions are:
\begin{enumerate}[label=(\alph*)]
\item $|P_{\alpha,n}(e^{i\theta})|$ increases with $\theta$ on $[0,\pi]$;
\item $F_{\alpha,n}$ maps $\D$ conformally and one-to-one onto a domain circularly
 symmetric with respect to the positive real axis;
\item for $z\in\D$ with $\Imag z>0$,
\begin{equation}\label{eq:printedC}
 \Imag\left\{
 \frac{z\,{}_2F_1(1-\alpha,1-n;2-\alpha-n;z)}{P_{\alpha,n}(z)-1}
 \right\}>0.
\end{equation}
\end{enumerate}
We denote the left-hand side of \eqref{eq:printedC} by
$E_{\alpha,n}(z)$ wherever its denominator is nonzero.
A domain $G$ is circularly symmetric with respect to the positive real axis if,
for every $\rho>0$, its intersection with $|w|=\rho$ is empty, the full circle,
or an arc centred at the positive real point $\rho$.
In particular, such a domain has the necessary property
\begin{equation}\label{eq:necessary}
 w\in G\setminus\{0\}\quad\Longrightarrow\quad |w|\in G.
\end{equation}
The results below prove (a), establish univalence in (b), and classify or disprove
the additional symmetry and sign assertions in the cases specified.
For $n=1$, $P=1-z$ and $F=-z$: the image is the unit disk, whereas
the quotient in (c) is the real constant $-1$ and its imaginary part is zero.
Thus the strict assertion (c) fails in this elementary degree. The mapping
equivalence and the nontrivial parameter classifications below concern $n\ge2$.

\section{Elementary identities and coefficient signs}

Fix $n$ and $\alpha$, and abbreviate $P=P_{\alpha,n}$.
The next identities identify the zero at $z=1$ and its derivative.
The derivative is strictly negative, a fact that will be used twice: to give a
strict positive term in the angular derivative of $|P|^2$, and to establish
injectivity of $P-1$ by a real-part estimate.

\begin{lemma}\label{lem:basic}
For $1\le\alpha\le2$ and $n\ge1$,
\begin{equation}\label{eq:P1}
 P(1)=0,\qquad
 P'(1)=-\delta,\qquad
 \delta=\frac{n!}{(\alpha+1)_{n-1}}>0.
\end{equation}
For $1<\alpha<2$ and $n\ge2$,
\begin{equation}\label{eq:signs}
 c_0=1,\qquad c_1=-A,\qquad
 A=\frac{\alpha n}{\alpha+n-1}\in(1,2),\qquad
 c_j>0\quad(2\le j\le n).
\end{equation}
For all $1\le\alpha\le2$, one has $c_j\ge0$ for $2\le j\le n$.
\end{lemma}

\begin{proof}
The identities
$(-n)_j=(-1)^j n!/(n-j)!$ and
$(1-\alpha-n)_j=(-1)^j(\alpha+n-j)_j$ give
\begin{equation}\label{eq:gen}
 \frac{(\alpha)_n}{n!}P(z)
 =[t^n](1-zt)^\alpha(1-t)^{-\alpha},
\end{equation}
where $[t^n]$ denotes coefficient extraction from the Taylor series at $t=0$.
At $z=1$, the expression on the right is $[t^n]1=0$.
Differentiating with respect to $z$ before setting $z=1$ gives
\[
 \frac{(\alpha)_n}{n!}P'(1)
 =[t^n]\frac{-\alpha t}{1-t}=-\alpha.
\]
This proves \eqref{eq:P1}.
For $1<\alpha<2$, $(-\alpha)_j>0$ when $j\ge2$, and
$(-n)_j/(1-\alpha-n)_j>0$ for $0\le j\le n$.
The formula for $c_1$ is immediate; $1<A<\alpha<2$ follows from $n>1$.
At $\alpha=1$ all $c_j$ with $j\ge2$ vanish, and at $\alpha=2$ only $c_2$
can be nonzero among them; it is nonnegative.
\end{proof}

Define the real coefficient correlations
\begin{equation}\label{eq:bk}
 b_k=\sum_{j=0}^{n-k}c_jc_{j+k}\qquad(0\le k\le n).
\end{equation}
For Laurent-series calculations, extend the notation by $b_{-k}=b_k$ and
$b_k=0$ for $|k|>n$.

\begin{lemma}\label{lem:b1}
If $1<\alpha<2$ and $n\ge2$, then $b_1<0$ and $b_n>0$.
\end{lemma}
\begin{proof}
By Lemma~\ref{lem:basic}, $S=\sum_{j=2}^{n}c_j=A-1\in(0,1)$.
All terms in this sum are positive, so
\[
 b_1=-A(1+c_2)+\sum_{j=2}^{n-1}c_jc_{j+1}
 \le -A+S^2<0.
\]
The sum is interpreted as zero if $n=2$.
Also $b_n=c_0c_n=c_n>0$.
\end{proof}

\section{A recurrence and positivity of the correlations}

The correlation $b_k$ measures the interaction between coefficients separated
by $k$ indices. These quantities are exactly the cosine coefficients of
$|P(e^{i\theta})|^2$. Their signs are therefore more useful for the boundary
problem than the signs of the original coefficients alone. The negative
correlation $b_1$ will provide the positive boundary datum for a recurrence
governing the remaining correlations.

\begin{lemma}\label{lem:recurrence}
Assume $1<\alpha<2$ and $n\ge3$. Put
\begin{align}
 f(j)&=(j^2-\alpha^2)(n^2-j^2),\label{eq:f}\\
 \mathfrak d_k&=k\bigl[(4k^2-2)(\alpha^2+n^2-k^2)+4\alpha^2n^2\bigr].\label{eq:d}
\end{align}
For $2\le k\le n-1$,
\begin{equation}\label{eq:recurrence}
 \mathfrak d_kb_k=(2k+1)f(k-1)b_{k-1}+(2k-1)f(k+1)b_{k+1}.
\end{equation}
\end{lemma}

\begin{proof}
Let $\DD=z\,d/dz$, $\sigma=\alpha+n$, $\tau=\alpha n$, and
$\beta=\alpha^2+n^2$.
The coefficient relation from \eqref{eq:defP}, or the hypergeometric
differential equation, yields
\begin{equation}\label{eq:odeP}
 \DD^2P=\sigma\DD P+\frac{\tau z}{1-z}P.
\end{equation}
For $q(z)=P(1/z)$, the chain rule gives
\begin{equation}\label{eq:odeq}
 \DD^2q=-\sigma\DD q-\frac{\tau}{1-z}q.
\end{equation}
These identities hold for $z\ne0,1$ and hence as rational-function identities.
Set
\[
 h=Pq=\sum_{k=-n}^{n}b_kz^k,
 \qquad v=(\DD P)q-P\DD q,
 \qquad w=\sigma h-v.
\]
Equations \eqref{eq:odeP}--\eqref{eq:odeq} give
\begin{align}
 \DD v&=\sigma\DD h+\tau\frac{1+z}{1-z}h,\label{eq:Dv}\\
 \DD^2h&=\sigma v-\tau h+2(\DD P)(\DD q).\label{eq:D2h}
\end{align}
Differentiating \eqref{eq:D2h} and substituting the same two differential
equations gives
\begin{equation}\label{eq:system}
 \DD w=-\tau\frac{1+z}{1-z}h,
 \qquad
 \DD^3h-\beta\DD h=\tau\frac{1+z}{1-z}w.
\end{equation}
The intermediate simplification is
\[
 2\DD\bigl((\DD P)(\DD q)\bigr)
 =-\tau\DD h-\tau\frac{1+z}{1-z}v,
\]
which also verifies the signs in \eqref{eq:system}.

Write $w=\sum w_kz^k$ and $L_k=k(k^2-\beta)b_k$.
Multiplying \eqref{eq:system} by $1-z$ and comparing coefficients gives
\begin{align}
 L_k-L_{k-1}&=\tau(w_k+w_{k-1}),\label{eq:L}\\
 kw_k-(k-1)w_{k-1}&=-\tau(b_k+b_{k-1}).\label{eq:w}
\end{align}
At adjacent indices these imply
\begin{align*}
 (2k-1)\tau w_k
 &=(k-1)(L_k-L_{k-1})-\tau^2(b_k+b_{k-1}),\\
 (2k+1)\tau w_k
 &=(k+1)(L_{k+1}-L_k)+\tau^2(b_{k+1}+b_k).
\end{align*}
Eliminating $w_k$ yields
\begin{align*}
 k\bigl[(4k^2-2)(k^2-\beta)-4\tau^2\bigr]b_k
 ={}&(2k+1)\bigl[(k-1)^4-\beta(k-1)^2+\tau^2\bigr]b_{k-1}\\
 &+(2k-1)\bigl[(k+1)^4-\beta(k+1)^2+\tau^2\bigr]b_{k+1}.
\end{align*}
Finally,
$j^4-\beta j^2+\tau^2=(j^2-\alpha^2)(j^2-n^2)=-f(j)$.
Multiplication by $-1$ proves \eqref{eq:recurrence}.
\end{proof}

The recurrence has a useful sign structure. Its coefficient involving $b_1$
has the opposite sign from the interior coefficients; together with $b_1<0$,
this produces a strictly positive first right-hand side. All other right-hand
sides vanish. Strict diagonal dominance then rules out a negative minimum.
We spell out this argument rather than invoking a matrix positivity theorem.

\begin{theorem}[Correlation positivity]\label{thm:positive}
For $1<\alpha<2$ and $n\ge2$, the quantities in \eqref{eq:bk} satisfy
\begin{equation}\label{eq:positive}
 b_k>0\qquad(2\le k\le n).
\end{equation}
For $\alpha=2$ they satisfy $b_k\ge0$ for $2\le k\le n$.
\end{theorem}

\begin{proof}
For $n=2$, $b_2=c_2>0$, so suppose $n\ge3$.
For $2\le j\le n-1$ one has $f(j)>0$, while $f(1)<0$ and $f(n)=0$.
Let
\[
 a_k=(2k+1)f(k-1),\qquad e_k=(2k-1)f(k+1).
\]
Thus $a_k>0$ for $3\le k\le n-1$, $e_k\ge0$ for $2\le k\le n-1$,
and $e_{n-1}=0$.
Treat \eqref{eq:recurrence} as equations for the finite vector
$(b_2,\ldots,b_{n-1})$. Its first row is
\begin{equation}\label{eq:firstrow}
 \mathfrak d_2b_2-e_2b_3=g,\qquad g=5f(1)b_1>0.
\end{equation}
If $n=3$, the term $e_2b_3$ is zero and is omitted.
The remaining rows, if any, are
\begin{equation}\label{eq:otherrows}
 \mathfrak d_kb_k-a_kb_{k-1}-e_kb_{k+1}=0
 \qquad(3\le k\le n-1),
\end{equation}
with the final zero-coefficient term omitted.

Every row has a strictly positive diagonal excess. In the first row,
\begin{equation}\label{eq:gap2}
 \mathfrak d_2-e_2=131+\alpha^2+n^2+11\alpha^2n^2>0.
\end{equation}
For $3\le k\le n-1$, direct expansion gives
\begin{equation}\label{eq:gapk}
 \mathfrak d_k-a_k-e_k
 =k\bigl[18k^2-2(\alpha^2+n^2)-4+8\alpha^2n^2\bigr]>0.
\end{equation}
Indeed, since $\alpha^2>1$ and $n\ge3$, the bracket is strictly greater than
$18k^2+6n^2-6$, which is positive.

Suppose the vector had a negative minimum $b_m$.
Each neighbouring entry is at least $b_m$ and every off-diagonal weight is
nonnegative. The left side of the corresponding row is therefore at most
its positive diagonal excess multiplied by $b_m$, and is strictly negative.
This contradicts the nonnegative right side of that row.
Hence all entries are nonnegative.
Equation \eqref{eq:firstrow} now implies $b_2>0$.
If any later entry were zero, its row in \eqref{eq:otherrows}, with
$a_k>0$, would force the preceding entry to be zero; iterating would contradict
$b_2>0$. Thus $b_2,\ldots,b_{n-1}>0$.
Finally $b_n>0$ by Lemma~\ref{lem:b1}.

For $\alpha=2$ and $n\ge2$,
\begin{equation}\label{eq:alpha2}
 P_{2,n}(z)=1-\frac{2n}{n+1}z+\frac{n-1}{n+1}z^2.
\end{equation}
Therefore $b_2=(n-1)/(n+1)>0$ and $b_k=0$ for $k\ge3$.
\end{proof}

\section{Boundary modulus monotonicity: solution of part (a)}

The squared modulus is a finite cosine series. At first sight, differentiating
that series leads to a sine sum with no evident sign. The identity obtained
from $P(1)=0$ eliminates its potentially problematic first coefficient and
rewrites every remaining term as a product of nonnegative factors. The
nonzero derivative $P'(1)$ supplies strictness.

\begin{theorem}\label{thm:monotone}
For every $n\ge1$ and $1\le\alpha\le2$, the function
\[
 \theta\longmapsto |P_{\alpha,n}(e^{i\theta})|
\]
is strictly increasing on $[0,\pi]$.
\end{theorem}

\begin{proof}
Put $H(\theta)=|P(e^{i\theta})|^2$.
The coefficients are real, so
\begin{equation}\label{eq:fourier}
 H(\theta)=b_0+2\sum_{k=1}^{n}b_k\cos(k\theta).
\end{equation}
Since $P(1)=0$, differentiation of the squared modulus at $\theta=0$ gives
$H''(0)=2P'(1)^2$. Differentiating \eqref{eq:fourier} twice consequently yields
\begin{equation}\label{eq:moment}
 \sum_{k=1}^{n}k^2b_k=-P'(1)^2.
\end{equation}
For $0<\theta<\pi$, eliminate $b_1$ using \eqref{eq:moment} to obtain
\begin{equation}\label{eq:derivative}
 H'(\theta)=2\sin\theta\left[
 P'(1)^2+\sum_{k=2}^{n}k b_k
 \left(k-\frac{\sin(k\theta)}{\sin\theta}\right)\right].
\end{equation}
For each integer $k\ge1$,
\[
 \frac{\sin(k\theta)}{\sin\theta}
 =e^{i(k-1)\theta}+e^{i(k-3)\theta}+\cdots+e^{-i(k-1)\theta},
\]
so its absolute value is at most $k$. In particular,
$k-\sin(k\theta)/\sin\theta\ge0$.
For $1<\alpha\le2$ and $n\ge2$, Theorem~\ref{thm:positive} and
Lemma~\ref{lem:basic} therefore imply the quantitative bound
\begin{equation}\label{eq:lowerbound}
 H'(\theta)\ge2\delta^2\sin\theta>0
 \qquad(0<\theta<\pi).
\end{equation}
If $n=1$ or $\alpha=1$, then $P(z)=1-z$ and the assertion follows from
$|1-e^{i\theta}|=2\sin(\theta/2)$.
Finally, integrating the strictly positive derivative proves strict increase of
$H$ on the closed interval, and the square-root function preserves that order.
\end{proof}

\begin{corollary}\label{cor:lowerbound}
For $0\le\theta\le\pi$ and $1\le\alpha\le2$,
\[
 |P_{\alpha,n}(e^{i\theta})|^2
 \ge 4\left(\frac{n!}{(\alpha+1)_{n-1}}\right)^2
 \sin^2(\theta/2).
\]
\end{corollary}
\begin{proof}
Integrate \eqref{eq:lowerbound} from $0$ to $\theta$, using $H(0)=0$.
In the elementary cases $n=1$ or $\alpha=1$ the formula is an equality.
\end{proof}

\section{A classification criterion for the mapping assertions}

For $1<\alpha\le2$ and $n\ge2$, let
\[
 P(z)=\sum_{j=0}^n c_jz^j
 ={}_2F_1(-\alpha,-n;1-\alpha-n;z),\qquad F=P-1,
\]
with the terminating interpretation at $\alpha=2$.
Define $A=-c_1=\alpha n/(\alpha+n-1)$ and
$\delta=n!/(\alpha+1)_{n-1}$.
The elementary coefficient identities are
\begin{equation}\label{eq:basic}
\begin{gathered}
 c_j\ge0\ (j\ge2),\quad P(1)=0,\quad P'(1)=-\delta,\\
 \sum_{j=2}^n c_j=A-1,\quad
 \sum_{j=2}^n(j-1)c_j=1-\delta.
\end{gathered}
\end{equation}
Here $0<\delta<1$ and $c_2>0$.
For completeness, the first two values at $1$ follow by differentiating
\[
 \frac{(\alpha)_n}{n!}P(z)
 =[u^n](1-zu)^\alpha(1-u)^{-\alpha}
\]
with respect to $z$ and then setting $z=1$.
The other identities follow by summation of the coefficients and their derivatives.

\begin{lemma}\label{lem:star}\label{prop:univalent}
$F$ is injective on the closed disk, has no zero there except $0$, and
\begin{equation}\label{eq:star}
 \Rea\frac{zF'(z)}{F(z)}\ge\delta>0\qquad(|z|\le1),
\end{equation}
where the quotient has its removable value $1$ at $0$.
\end{lemma}
\begin{proof}
By \eqref{eq:basic}, $\Rea[-F'(z)]\ge\delta$ on the closed disk.
For two distinct points, integration of $-F'$ along their joining segment
shows that $-(F(z_2)-F(z_1))/(z_2-z_1)$ has positive real part.
Thus $F$ is injective and its derivative does not vanish.
Also
\[
 \left|-A+\sum_{j=2}^n c_jz^{j-1}\right|\ge A-(A-1)=1.
\]
Since
\[
 \frac{zF'}F-1
 =\frac{\sum_{j=2}^n(j-1)c_jz^{j-1}}
 {-A+\sum_{j=2}^n c_jz^{j-1}},
\]
its modulus is at most $1-\delta$, proving \eqref{eq:star}.
\end{proof}

Set
\[
 d_k=\sum_{j=1}^{n-k}c_jc_{j+k},\qquad
 Q_{\alpha,n}(x)=-\sum_{k=1}^{n-1}k d_k U_{k-1}(x),
\]
where $U_m$ is the Chebyshev polynomial of the second kind.
Write
\[
 E_{\alpha,n}(z)=\Ima\left\{
 \frac{z\,{}_2F_1(1-\alpha,1-n;2-\alpha-n;z)}{P(z)-1}\right\}.
\]

\begin{theorem}\label{thm:criterion}
The following are equivalent:
\begin{enumerate}
\item $F(\D)$ is circularly symmetric about the positive real axis;
\item $E_{\alpha,n}(z)>0$ for $z\in\D$ with $\Ima z>0$;
\item $Q_{\alpha,n}(x)\ge0$ for every $x\in[-1,1]$.
\end{enumerate}
Thus a fixed-degree classification is a finite real-polynomial sign problem.
\end{theorem}
\begin{proof}
Let $R(z)=zF'(z)/F(z)$, with its value at zero filled in.
Lemma~\ref{lem:star} makes $R$ analytic in a neighbourhood of the closed disk.
Since $P'=-A\,{}_2F_1(1-\alpha,1-n;2-\alpha-n;z)$,
\begin{equation}\label{eq:E}
 E_{\alpha,n}(z)=-A^{-1}\Ima R(z).
\end{equation}
For $0<\theta<\pi$, Fourier expansion gives
\begin{equation}\label{eq:boundary}
 \frac{d}{d\theta}|F(e^{i\theta})|^2
 =2\sin\theta\,Q_{\alpha,n}(\cos\theta)
 =-2|F(e^{i\theta})|^2\Ima R(e^{i\theta}).
\end{equation}
The harmonic function $-\Ima R$ vanishes on the real diameter.
If $Q\ge0$, its boundary values on the upper semicircle are nonnegative,
so the minimum principle gives nonnegativity throughout the upper half-disk.
It is not identically zero: near zero,
$R(z)=1-(c_2/A)z+O(z^2)$, with $c_2>0$.
The strong minimum principle therefore gives strict positivity inside.
Conversely, interior positivity implies nonnegative boundary values by
continuity. Equation~\eqref{eq:boundary} and continuity at $x=\pm1$
then give $Q\ge0$ on the closed interval. This proves the equivalence of 2 and 3.

To interpret the geometry, the boundary curve $F(e^{i\theta})$ is a simple
closed curve with strictly increasing argument, by \eqref{eq:star}.
It winds once around $0$ and consequently is a positive radial graph;
the image is its interior. Real coefficients imply reflection symmetry.
Moreover, if an image is real, injectivity and conjugation force its preimage
to be real. Thus the upper half-disk maps into the lower half-plane, since
$F'(0)<0$. As $\theta$ runs from $0$ to $\pi$, the boundary argument
runs strictly from $-\pi$ to $0$, because $F(1)=-1$ and
$F(-1)>0$.
For a reflection-symmetric radial graph, circular symmetry about the positive
axis is equivalent to its radius being nondecreasing as the lower boundary
argument runs from $-\pi$ to $0$: each superlevel set of the radial function
must be an arc centred at the positive axis.
By the strict increase of the argument and \eqref{eq:boundary}, this is exactly
$Q\ge0$. This proves the remaining equivalence.
\end{proof}

\section{Exact counterexamples}
For the symmetry question it is helpful to compare the largest positive real
point approached by the image with the moduli of other image points.
Circular symmetry requires the positive real point at the same modulus as
every nonzero image point to belong to the domain. The following cubic
violates exactly this requirement.

\begin{proposition}[Counterexample to circular symmetry]\label{prop:counterB}
For $\alpha=11/10$ and $n=3$, the domain $F_{\alpha,n}(\D)$ is not
circularly symmetric with respect to the positive real axis.
\end{proposition}

\begin{proof}
At these parameters,
\begin{equation}\label{eq:cubic}
 P(z)=1+\frac{-231z+11z^2+3z^3}{217},
 \qquad F(z)=\frac{-231z+11z^2+3z^3}{217}.
\end{equation}
Let $G=F(\D)$ and $R_0=239/217=F(-1)$.
Since $F$ has real coefficients and is injective on $\D$, if $F(z)$ is real
then $F(\overline z)=\overline{F(z)}=F(z)$, so $z=\overline z$.
Moreover, $F'(x)<0$ for $-1\le x\le1$, by Lemma~\ref{prop:univalent}.
As $F(1)=-1$, we obtain
\begin{equation}\label{eq:realimage}
 G\cap\mathbb R=(-1,R_0).
\end{equation}

For $z=e^{i\theta}$ and $x=\cos\theta$, direct expansion of \eqref{eq:cubic}
gives
\begin{equation}\label{eq:boundaryexcess}
 |F(e^{i\theta})|^2-R_0^2
 =-\frac{132}{217^2}(x+1)(17+21x).
\end{equation}
Choose the unit-circle point
\[
 z_*=-\frac9{10}+i\frac{\sqrt{19}}{10}.
\]
Equation \eqref{eq:boundaryexcess} gives
\begin{equation}\label{eq:excessexact}
 |F(z_*)|^2-R_0^2=\frac{627}{25\cdot217^2}>0.
\end{equation}
By continuity, $|F(rz_*)|>R_0$ for some $r<1$ sufficiently close to $1$.
Thus $w=F(rz_*)\in G$ has $\rho=|w|>R_0$, whereas
$\rho\notin G$ by \eqref{eq:realimage}.
This contradicts the necessary property \eqref{eq:necessary} of circular
symmetry, and proves the assertion.
\end{proof}

\section{An exact interior counterexample to part (c)}

The same cubic permits a direct rational evaluation of the printed
imaginary-part expression. The point used below is strictly inside the disk,
so a boundary singularity or a limiting interpretation cannot account for the
sign violation. Both the polynomial and the shifted hypergeometric polynomial
are finite, and the calculation can be checked using rational arithmetic.

\begin{proposition}\label{prop:counterC}
Inequality \eqref{eq:printedC} is false at
\[
 \alpha=\frac{11}{10},\qquad n=3,\qquad
 z_0=-\frac{99}{100}+\frac{i}{100}.
\]
\end{proposition}

\begin{proof}
Use the cubic \eqref{eq:cubic}. The hypergeometric differentiation formula~\cite[Eq.~15.5.1]{DLMF} gives
\[
 P'(z)=-\frac{231}{217}
 {}_2F_1\left(-\frac1{10},-2;-\frac{21}{10};z\right).
\]
Hence the complex expression inside the imaginary part in
\eqref{eq:printedC} equals
\begin{equation}\label{eq:Cratio}
 -\frac{217}{231}\frac{zF'(z)}{F(z)}.
\end{equation}
Let $S(z)=-231+11z+3z^2$, so $F(z)=zS(z)/217$.
For $|z|\le1$, $|11z+3z^2|\le14<231$, so $S(z)\ne0$.
For $z=x+iy\ne0$ in this disk,
\begin{equation}\label{eq:imformula}
 \Imag\frac{zF'(z)}{F(z)}
 =\Imag\left(1+\frac{z(11+6z)}{S(z)}\right)
 =\frac{y[-2541-2772x+33(x^2+y^2)]}{|S(z)|^2}.
\end{equation}
The last equality follows by multiplying the second fraction by
$\overline{S(z)}/\overline{S(z)}$.

At $z=z_0$, $|z_0|^2=4901/5000<1$ and $\Imag z_0=1/100>0$.
Also
\[
 S(z_0)=-\frac{4779}{20}+i\frac{253}{5000},\qquad
 |S(z_0)|^2=\frac{1427427626509}{25000000},
\]
and
\[
 -2541-2772\Real z_0+33|z_0|^2=\frac{1178133}{5000}>0.
\]
Equations \eqref{eq:Cratio}--\eqref{eq:imformula} therefore give the exact value
\begin{equation}\label{eq:exactC}
 \Imag\left\{
 \frac{z_0\,{}_2F_1(-1/10,-2;-21/10;z_0)}{P(z_0)-1}
 \right\}
 =-\frac{55336550}{1427427626509}<0.
\end{equation}
All denominators are nonzero and the point is strictly inside the prescribed
upper half-disk. This disproves \eqref{eq:printedC}.
\end{proof}

\section{Complete classifications in degrees two, three and four}

In degree two, $F=-Az+Bz^2$ with $A,B>0$, and
$Q_{\alpha,2}=AB>0$. Thus both assertions hold for every $1<\alpha\le2$.

In degree three, write $F=-Az+Bz^2+Cz^3$, where, for $t=\alpha-1$,
\[
 A=\frac{3(t+1)}{t+3},\quad
 B=\frac{3t(t+1)}{(t+2)(t+3)},\quad
 C=\frac{t(1-t)}{(t+2)(t+3)}.
\]
Here
\[
 Q_{\alpha,3}(x)=AB-BC+4ACx.
\]
Its minimum is at $x=-1$ and equals $-T$, where
\[
 T=-AB+4AC+BC
 =\frac{6t(t+1)(1-6t-4t^2)}{(t+2)^2(t+3)^2}.
\]
Theorem~\ref{thm:criterion} therefore yields
\begin{equation}\label{eq:cubicclass}
 \text{both assertions hold in degree three}
 \quad\Longleftrightarrow\quad
 \frac{1+\sqrt{13}}4\le\alpha\le2.
\end{equation}
This includes the threshold itself, because nonnegative boundary values
give a strict interior inequality by the strong minimum principle.

\begin{theorem}\label{thm:quartic}
In degree four, both assertions hold for every $1<\alpha\le2$.
\end{theorem}
\begin{proof}
For $t=\alpha-1\in(0,1)$ and $D=(t+2)(t+3)(t+4)$, write
\[
 F=-Az+Bz^2+Cz^3+Hz^4,
\]
where
\[
\begin{aligned}
 A&=\frac{4(t+1)}{t+4},& B&=\frac{6t(t+1)}{(t+3)(t+4)},\\
 C&=\frac{4t(t+1)(1-t)}D,& H&=\frac{t(1-t)(2-t)}D.
\end{aligned}
\]
All four coefficients are positive. The correlations are
\[
 d_1=-AB+BC+CH,\quad d_2=-AC+BH,\quad d_3=-AH.
\]
Thus
\begin{equation}\label{eq:quarticQ}
 Q_{\alpha,4}(x)=12AHx^2+4(AC-BH)x+AB-BC-CH-3AH.
\end{equation}
Let $\Delta$ be the discriminant of this quadratic. Expansion and collection
of the powers of $t$ give
\begin{equation}\label{eq:disc}
 \Delta=-\frac{64t^2(1-t)(t+1)^2(t+2)}{D^4}\,W(t),
\end{equation}
where
\[
 W(t)=1440+10464t+8224t^2+876t^3-242t^4-27t^5+t^6.
\]
For $0\le t\le1$,
\[
 W(t)\ge1440-242-27=1171>0.
\]
Therefore $\Delta<0$. Since the leading coefficient $12AH$ is positive,
$Q_{\alpha,4}(x)>0$ for every real $x$, in particular on $[-1,1]$.
Theorem~\ref{thm:criterion} applies.
At $\alpha=2$, $F=-\frac85z+\frac35z^2$, so
$Q_{2,4}=24/25>0$ directly.
\end{proof}

More generally, at $\alpha=2$ every degree $n\ge2$ reduces to
$F=-2nz/(n+1)+(n-1)z^2/(n+1)$, so both assertions hold.
The formulas above do not classify every higher degree. Theorem~\ref{thm:criterion}
supplies an exact test, while Theorem~\ref{thm:explicit-range} below gives
an explicit sufficient parameter region valid in every degree.

\section{Complete classifications in degrees five through ten}\label{sec:finite-class}

For the remaining finite classifications we use the following theorem.
The elementary degree-five argument and the exact certificates below
establish positivity on entire parameter rectangles, not merely on a grid.

\begin{theorem}\label{thm:finite-class}
For $n=6,8,10$, both mapping assertions in
Theorem~\ref{thm:criterion} hold for every $1<\alpha\le2$.
For $n=5,7,9$, they hold exactly for $\alpha_n\le\alpha\le2$,
where $\alpha_n=1+t_n$ and $t_n$ is the unique zero in $(0,1)$ of
$B_n$ defined below. The transition parameters satisfy
\[
\alpha_9<\alpha_7<\alpha_5<\alpha_3=(1+\sqrt{13})/4,
\]
and numerically
\[
\alpha_5\approx1.140326271067,\quad
\alpha_7\approx1.132183780912,\quad
\alpha_9\approx1.126082632311.
\]
The decimal values are illustrative; the polynomial equations and rational
brackets in the supplementary certificate specify the roots exactly.
\end{theorem}

\subsection{An elementary degree-five proof}

Let $D_5(t)=(t+2)(t+3)(t+4)(t+5)$ and $y=x+1$.
Exact coefficient expansion gives
\begin{equation}\label{eq:five}
 Q_{1+t,5}(x)=\frac{20t(t+1)}{D_5(t)^2}
 \left[2B_5(t)+(1-t)(t+2)y\{p_1(t)+p_2(t)y+p_3(t)y^2\}\right],
\end{equation}
where
\begin{align*}
 p_1(t)&=4(21t^4+76t^3-9t^2-124t+240),\\
 p_2(t)&=3(2-t)(t+3)(15t^2+27t-76),\\
 p_3(t)&=8(3-t)(2-t)(t+3)(t+4).
\end{align*}
For $0<t<1$, $p_3>0$, and the discriminant is
\[
 p_2^2-4p_1p_3=-(2-t)(t+3)W(t),
\]
with
\[
 W(t)=56736+52416t+70130t^2+39125t^3+4861t^4-3101t^5-663t^6.
\]
Since $W(t)\ge56736-3101-663=52972>0$ on $[0,1]$, the quadratic
in braces in~\eqref{eq:five} is strictly positive for every real $y$.
It follows that $Q_{1+t,5}$ has its unique minimum on $[-1,1]$ at $x=-1$.
Therefore
\[
 Q_{1+t,5}(x)\ge0\ \hbox{for all }x\in[-1,1]
 \quad\Longleftrightarrow\quad B_5(t)\ge0.
\]
At $t=1$, $Q$ is a positive constant, so the same classification includes
$\alpha=2$. Theorem~\ref{thm:criterion} gives the degree-five assertion.

\subsection{Endpoint polynomials and transition parameters}\label{sec:endpoint}
The relevant polynomials, written in ascending powers, are
\begin{align*}
B_{5}(t)={}&-78+473t+529t^{2}+390t^{3}+318t^{4}\\
&+142t^{5}+26t^{6}
\end{align*}

\begin{align*}
B_{7}(t)={}&-18180+112908t+159853t^{2}+174652t^{3}+177083t^{4}\\
&+114926t^{5}+50212t^{6}+16928t^{7}+4542t^{8}+796t^{9}\\
&+80t^{10}
\end{align*}

\begin{align*}
B_9(t)={}&-29075760+184949676t+303102072t^2\\
&+403089909t^3+466696043t^4+367031019t^5\\
&+212045129t^6+98507046t^7+37072730t^8\\
&+10964298t^9+2586862t^{10}+480930t^{11}\\
&+71902t^{12}+7242t^{13}+502t^{14}.
\end{align*}

Their constant coefficients are negative and all other coefficients are
strictly positive. Thus $B_n'(t)>0$ for $t\ge0$. Since $B_n(0)<0<B_n(1)$,
each has exactly one root $t_n\in(0,1)$.
The roots can be isolated by rational bisection; the source package records
exact rational brackets after eighty steps. In particular,
\[
 \alpha_9<\alpha_7<\alpha_5<\frac{1+\sqrt{13}}4.
\]
The final quantity is the cubic transition from \eqref{eq:cubicclass}.
This ordering concerns these computed degrees only.

\subsection{Exact positivity certificates for degrees six through ten}
Put $D_n(t)=\prod_{j=2}^n(t+j)$ and define the polynomial $H_n$ by
\begin{equation}\label{eq:normalize}
 D_n(t)^2Q_{1+t,n}(x)=K_n t(t+1)H_n(t,x),
\end{equation}
where $H_n$ has integer coefficients with greatest common divisor one.
The constants, verified by exact expansion, are
\[
 (K_5,K_6,K_7,K_8,K_9,K_{10})=(20,24,56,64,144,160).
\]
For the odd degrees in this list,
\[
 H_n(t,-1)=\eta_nB_n(t),\qquad (\eta_5,\eta_7,\eta_9)=(2,6,8),
\]
and
\[
 H_n(t,x)-H_n(t,-1)=(1-t)(x+1)R_n(t,x),
\]
where $R_n$ is a polynomial. We certify $R_5,R_7,R_9>0$ on
$[0,1]\times[-1,1]$ and $H_6,H_8,H_{10}>0$ on the same rectangle.

We use the convex-hull property of the Bernstein basis; for its broader
theory and computational applications see Farouki~\cite{Farouki12}.
For completeness, consider a polynomial on a rectangle $t\in[0,1]$,
$x\in[a,b]$. Substitute $x=a+(b-a)u$ and write
\[
 p(t,a+(b-a)u)=\sum_{k=0}^m\sum_{\ell=0}^q A_{k\ell}t^ku^\ell.
\]
Its tensor Bernstein coefficients are
\begin{equation}\label{eq:bern}
 \beta_{ij}=\sum_{k\le i,\ \ell\le j}A_{k\ell}
 \frac{\binom{i}{k}}{\binom{m}{k}}
 \frac{\binom{j}{\ell}}{\binom{q}{\ell}}.
\end{equation}
Indeed, these coefficients give the exact identity
\[
 p(t,a+(b-a)u)=\sum_{i=0}^m\sum_{j=0}^q\beta_{ij}
 \binom mi t^i(1-t)^{m-i}\binom qj u^j(1-u)^{q-j}.
\]
The basis functions are nonnegative and sum to one, so positivity of all
$\beta_{ij}$ proves positivity throughout the rectangle.

Use the five intervals
\begin{gather*}
 I_1=[-1,-3/4],\quad I_2=[-3/4,-1/2],\quad I_3=[-1/2,0],\\
 I_4=[0,1/2],\quad I_5=[1/2,1].
\end{gather*}
Table~\ref{tab:cert} gives the exact minimum Bernstein coefficient on each
rectangle. The certified polynomial is $R_n$ for odd $n$ and $H_n$ for even
$n$. In increasing order of $n$, their bidegrees are
\[
 (5,2),\ (8,4),\ (9,4),\ (12,6),\ (13,6),\ (16,8).
\]
\begin{table}[ht]\centering\small
\caption{Strictly positive minima of the exact Bernstein coefficients.}
\label{tab:cert}
\resizebox{\textwidth}{!}{\begin{tabular}{rrrrrr}\toprule
$n$ & $I_1$ & $I_2$ & $I_3$ & $I_4$ & $I_5$\\\midrule
$5$ & $\frac{12877}{10}$ & $840$ & $336$ & $228$ & $408$\\
$6$ & $2655$ & $2070$ & $4320$ & $6300$ & $10080$\\
$7$ & $\frac{95023927}{96}$ & $399600$ & $253260$ & $213840$ & $205740$\\
$8$ & $2027466$ & $\frac{7421085}{2}$ & $5191200$ & $7408800$ & $13898304$\\
$9$ & $\frac{90688832349}{52}$ & $856396800$ & $499322880$ & $432262656$ & $438032448$\\
$10$ & $3255422400$ & $17603308800$ & $14842440000$ & $25593148800$ & $52665292800$\\
\bottomrule\end{tabular}}\end{table}

All 2275 coefficients are included as rational numbers in the accompanying
certificate file. The derivation script reconstructs the Bernstein identity
symbolically. A second checker uses only Python's standard-library
\texttt{Fraction} arithmetic to recompute every coefficient, check every
interval cover and endpoint identity, and perform 420 exact comparisons
against direct evaluations of the original hypergeometric coefficients.
The latter evaluations are additional checks; the proof of positivity is
the full polynomial identity and positive Bernstein representation.

For even $n=6,8,10$, equation~\eqref{eq:normalize} now gives $Q>0$ for
every $0<t\le1$ and $x\in[-1,1]$. For odd $n=5,7,9$, the difference
identity proves that the minimum is attained at $x=-1$ for $0<t<1$.
Its sign is exactly the sign of $B_n(t)$. At $t=1$ one has directly
\[
 Q_{2,n}(x)=\frac{2n(n-1)}{(n+1)^2}>0.
\]
This proves all cases of Theorem~\ref{thm:finite-class}. At $t=t_n$, the boundary
polynomial vanishes at $-1$ but is nonnegative everywhere; the strong
minimum principle in Theorem~\ref{thm:criterion} still gives the strict
interior inequality.

\section{An obstruction in every odd degree}
The cubic exception is part of a general odd-degree phenomenon. The next
result is local in the parameter and does not assert a single threshold
for each degree.
\begin{theorem}\label{thm:odd}
For each odd $n\ge3$ there is $\varepsilon_n>0$ such that both the
circular-symmetry assertion and the printed imaginary-part assertion fail
for $1<\alpha<1+\varepsilon_n$. For every fixed $n\ge2$, both assertions
hold for all $\alpha\le2$ sufficiently close to $2$.
\end{theorem}
\begin{proof}
Put $t=\alpha-1$. For fixed $n$, the finite coefficient formula gives
\[
 c_1=-1-\frac{n-1}{n}t+O(t^2),\qquad
 c_j=\frac{t}{j(j-1)}+O(t^2),\quad 2\le j\le n.
\]
For the latter expansion, $(-1-t)_j=t(j-2)!+O(t^2)$ and
$(-n)_j/(-n-t)_j=1+O(t)$.
Thus the correlations of $F$ satisfy
$d_k=-t/[k(k+1)]+O(t^2)$, and
\[
 Q_{1+t,n}(x)=t\sum_{k=1}^{n-1}\frac{U_{k-1}(x)}{k+1}+O(t^2).
\]
All remainders are for fixed degree; the last one is uniform on $[-1,1]$
because the sum is finite. If $n=2m+1$, use
$U_{k-1}(-1)=(-1)^{k-1}k$ and pair consecutive terms to obtain
\[
 Q_{1+t,2m+1}(-1)
 =-t\sum_{j=1}^m\frac1{2j(2j+1)}+O(t^2)<0
\]
for sufficiently small positive $t$. Theorem~\ref{thm:criterion} proves
the failure of both assertions. In particular, continuity makes $Q$
negative also at points just larger than $-1$; hence the sign failure
is not confined to the endpoint of the boundary interval.

At $\alpha=2$, direct evaluation gives
\[
 Q_{2,n}(x)=\frac{2n(n-1)}{(n+1)^2}>0.
\]
The coefficients of $Q$ depend continuously on $\alpha$ near $2$.
Uniform continuity on the compact $x$ interval therefore preserves a
positive minimum for all $\alpha\le2$ sufficiently close to $2$.
Theorem~\ref{thm:criterion} proves the second assertion.
\end{proof}
\begin{remark}
Neither the existence of a unique transition in every odd degree nor
validity throughout the full parameter range in every even degree has
been proved here. Numerical samples may suggest these questions, but
cannot settle them.
\end{remark}
\section{A regularized beta integral and real convexity}
The integral in the next proposition is regularized at zero by removing two
Taylor terms. It is an identity of polynomials and does not assume an
Euler integral with inadmissible parameters.

\begin{proposition}\label{prop:beta}
Let $n\ge2$ and $1<\alpha<2$. Set
$C_{\alpha,n}=\Gamma(n)/[\Gamma(-\alpha)\Gamma(n+\alpha)]>0$.
For every $z\in\mathbb C$,
\begin{align}
P_{\alpha,n}(z)={}&1-Az+C_{\alpha,n}\int_0^1
t^{-\alpha-1}(1-t)^{\alpha-1}\notag\\[-2pt]
&\quad\cdot\big[(1-t+tz)^n-(1-t)^n-ntz(1-t)^{n-1}\big]\,dt.
\label{eq:regularized}
\end{align}
Moreover, if $T$ has the beta distribution with parameters $2-\alpha$ and
$\alpha$, then
\begin{align}\label{eq:beta-second}
P_{\alpha,n}''(z)&=K_{\alpha,n}\,\mathbb E[(1-T+Tz)^{n-2}],\notag\\
K_{\alpha,n}&=\frac{\alpha(\alpha-1)n(n-1)\Gamma(n)\Gamma(\alpha)}{\Gamma(n+\alpha)}.
\end{align}
\end{proposition}
\begin{proof}
The bracket in \eqref{eq:regularized} equals
$\sum_{j=2}^n\binom nj t^j(1-t)^{n-j}z^j$. Its coefficient after integration is
\[
C_{\alpha,n}\binom nj B(j-\alpha,n+\alpha-j)
=\binom nj\frac{\Gamma(j-\alpha)\Gamma(n+\alpha-j)}
{\Gamma(-\alpha)\Gamma(n+\alpha)}=c_j.
\]
All beta parameters are positive. The bracket is $O(t^2)$ at zero, and
the integrand is $O(t^{1-\alpha})$ there; the finite expansion also proves
integrability at one. Differentiating this finite polynomial identity twice
gives
\[
P''(z)=C_{\alpha,n}n(n-1)\int_0^1
t^{1-\alpha}(1-t)^{\alpha-1}(1-t+tz)^{n-2}\,dt.
\]
Normalization by $B(2-\alpha,\alpha)$ proves \eqref{eq:beta-second}.
\end{proof}

\begin{proposition}\label{prop:real-convex}
For every $n\ge2$ and $1<\alpha\le2$,
$P_{\alpha,n}''(x)>0$ on $[-1,1]$. Hence $P'_{\alpha,n}(x)<0$ there and
$P_{\alpha,n}(x)>0$ for $-1\le x<1$.
\end{proposition}
\begin{proof}
For $1<\alpha<2$, write $m=n-2$ and
$w(t)=t^{1-\alpha}(1-t)^{\alpha-1}/B(2-\alpha,\alpha)$.
If $m$ is even, positivity in \eqref{eq:beta-second} follows immediately.
For odd $m$, it is immediate when $x\ge0$. For $-1\le x<0$, pair $t$ and
$1-t$ over $0<t<1/2$ and set
$u=1-(1-x)t$, $v=x+(1-x)t$. Then $u>0$, $u-v>0$ and $u+v=1+x\ge0$,
so $u\ge|v|$. Since $w(t)/w(1-t)=(t/(1-t))^{2-2\alpha}>1$,
\[
w(t)u^m+w(1-t)v^m\ge[w(t)-w(1-t)]u^m>0.
\]
This proves strict positivity after integration. At $\alpha=2$ use
\eqref{eq:alpha2}. Finally $P'(1)=-\delta<0$ and $P(1)=0$ give the
remaining assertions by strict convexity and monotonicity.
\end{proof}

\section{Endpoint identities and a uniform even-degree endpoint theorem}
All assertions in this section concern the endpoints of the polynomial
criterion. They are not substitutes for its whole-interval requirement.

\begin{proposition}\label{prop:endpoints}
For $n\ge2$ and $1<\alpha\le2$,
\begin{align}
Q_{\alpha,n}(1)&=\delta[(\alpha-1)(n-1)-1+\delta]>0,
\label{eq:Qplus}\\
Q_{\alpha,n}(-1)&=F(-1)[F''(-1)-F'(-1)]-F'(-1)^2.
\label{eq:Qminus}
\end{align}
Writing $p=P(-1)$ and $q=-P'(-1)/P(-1)$, the latter is
\begin{equation}\label{eq:Qpq}
\frac{Q_{\alpha,n}(-1)}{p^2}
=\left(1-\frac1p\right)\left[(\alpha+n)q-\frac{\alpha n}{2}\right]-q^2.
\end{equation}
\end{proposition}
\begin{proof}
Differentiate \eqref{eq:gen} twice at $1$ to obtain
$P''(1)=(\alpha-1)(n-1)\delta$.
Equation~\eqref{eq:boundary} implies $Q(1)=-R'(1)$ and $Q(-1)=-F(-1)^2R'(-1)$,
where $R=zF'/F$. Substitution gives \eqref{eq:Qplus} and \eqref{eq:Qminus}.
The differential equation at $-1$ is
$P''(-1)=-(\alpha+n-1)P'(-1)-\alpha nP(-1)/2$,
which gives \eqref{eq:Qpq}. To check strict positivity in \eqref{eq:Qplus},
put $t=\alpha-1>0$. The function
$\delta(t)=\prod_{j=2}^n(1+t/j)^{-1}$ is strictly convex, so
$\delta(t)>1-t\sum_{j=2}^n1/j$. Hence its bracket exceeds
$t(n-1-\sum_{j=2}^n1/j)>0$.
\end{proof}

Define $g_n$ and $h_n$ by
\begin{equation}\label{eq:MLgen}
\left(\frac{1+w}{1-w}\right)^a=\sum_{n=0}^\infty g_n(a)w^n,
\qquad h_n(a)=\frac{(a)_n}{n!}.
\end{equation}
These are the Mittag--Leffler polynomials with the normalization in
\cite{Paris12}. Differentiation gives
\begin{equation}\label{eq:MLrec}
g_0(a)=1,\quad g_1(a)=2a,\quad
(n+1)g_{n+1}(a)=2ag_n(a)+(n-1)g_{n-1}(a).
\end{equation}
In particular $g_n(a)>0$ for $a>0$.

\begin{lemma}\label{lem:endpoint-rec}
Put $t=\alpha-1$, $p_n=P_{\alpha,n}(-1)$, and
$e_n=\alpha g_n(t)/g_n(\alpha)$. Then
\begin{align}
p_n&=g_n(\alpha)/h_n(\alpha),&
-\frac{P'_{\alpha,n}(-1)}{P_{\alpha,n}(-1)}&=\frac{\alpha-e_n}{2},\label{eq:pe}\\
e_{n+1}&=\frac{\alpha(\alpha-1)-(n+1-\alpha)e_n}{n+\alpha+e_n},&
\frac{p_{n+1}}{p_n}&=1+\frac{e_n}{n+\alpha}.\label{eq:e-rec}
\end{align}
For even $n\ge2$ one has $0<e_n\le\alpha(\alpha-1)/(2n)$.
For every $n\ge4$, $p_n>\alpha+1$.
\end{lemma}
\begin{proof}
The first formula follows from \eqref{eq:gen} at $z=-1$.
If $G(w)=((1+w)/(1-w))^\alpha$, then
$\alpha G/(1+w)=(1-w)G'/2$.
Coefficient extraction, followed by \eqref{eq:MLrec}, gives
\begin{align*}
P'_{\alpha,n}(-1)&=-\frac{ng_n(\alpha)-(n-1)g_{n-1}(\alpha)}{2h_n(\alpha)},\\
(n-1)g_{n-1}(\alpha)-(n-\alpha)g_n(\alpha)&=\alpha g_n(\alpha-1).
\end{align*}
These identities give \eqref{eq:pe}--\eqref{eq:e-rec}.
For the even-degree bound write
$f_n(u)=[\alpha(\alpha-1)-(n+1-\alpha)u]/(n+\alpha+u)$
and $b_n=\alpha(\alpha-1)/(2n)$. Since
$f_n'(u)=-n(n+1)/(n+\alpha+u)^2<0$, its two-step composition is increasing
on the relevant nonnegative interval. Direct simplification gives
\begin{equation}\label{eq:barrier}
f_{n+1}(f_n(b_n))-b_{n+2}
=-\frac{\alpha(\alpha-2)^2(\alpha-1)^2}
{2(\alpha+n)(n+2)(\alpha^2+\alpha n-\alpha+n^2+n)}\le0.
\end{equation}
Here $f_n(b_n)>0$; thus the composition has positive denominators on
the comparison interval. The initial inequality
$e_2=(\alpha-1)^2/\alpha\le\alpha(\alpha-1)/4$
follows from $(\alpha-2)^2\ge0$. Induction in steps of two proves the bound.
Finally \eqref{eq:e-rec} makes $p_n$ strictly increasing, and
\[
p_4-(\alpha+1)=
\frac{t(4+4t+5t^2-t^3)}{(\alpha+1)(\alpha+2)(\alpha+3)}>0.
\]
This proves the last assertion.
\end{proof}

\begin{theorem}\label{thm:even-endpoint}
For every even $n\ge2$ and $1<\alpha\le2$, $Q_{\alpha,n}(-1)>0$.
\end{theorem}
\begin{proof}
The case $n=2$ is already classified. For even $n\ge4$, put
$p=p_n$, $e=e_n$, and $r=1-2/p$. Equations \eqref{eq:Qpq} and \eqref{eq:pe} give
\begin{equation}\label{eq:Phi}
\frac{4Q_{\alpha,n}(-1)}{p^2}
=r[\alpha^2-(n+\alpha)e]-(n-\alpha)e-e^2.
\end{equation}
By Lemma~\ref{lem:endpoint-rec},
$r>(\alpha-1)/(\alpha+1)$ and $e\le\alpha(\alpha-1)/(2n)$.
On this range the right side increases with $r$ and decreases with $e$:
$\alpha^2-(n+\alpha)e>0$ and
$-(n+\alpha)r-(n-\alpha)-2e<0$.
Substitution therefore gives
\[
\frac{4Q_{\alpha,n}(-1)}{p^2}
\ge\frac{\alpha^2(\alpha-1)(4n+1-\alpha^2)}{4n^2(\alpha+1)}>0.
\]
\end{proof}

\begin{proposition}\label{prop:threshold-equation}
Let $U=g_n(\alpha)$, $V=(n-1)g_{n-1}(\alpha)$ and $H=h_n(\alpha)$.
Then
\begin{equation}\label{eq:endpoint-polynomial}
4H^2Q_{\alpha,n}(-1)
=n^2U^2-2\alpha UV-V^2-2H[n^2U-(\alpha+n)V].
\end{equation}
For every odd $n\ge3$, this endpoint expression has at least one zero
in $(1,2)$. Uniqueness is not asserted.
\end{proposition}
\begin{proof}
Substitute \eqref{eq:pe} and the displayed derivative formula in
\eqref{eq:Qminus}, or use \eqref{eq:Qpq}.
Theorem~\ref{thm:odd} gives a negative endpoint value near $1$ and a positive
value at $2$; continuity proves existence of a zero.
\end{proof}

\subsection{A polynomial normalization and certified odd endpoint roots}
Let $\mathcal B_n(a)$ denote the right-hand side of
\eqref{eq:endpoint-polynomial}. This notation distinguishes the general
endpoint expression from the primitive polynomials $B_5,B_7,B_9$ above.

\begin{proposition}\label{prop:odd-normalization}
For odd $n\ge3$, the expression
\[
C_n(t)=\frac{\mathcal B_n(1+t)}{t(1+t)^3}
\]
is a polynomial of degree $2n-4$. Its constant and leading coefficients are
\begin{align*}
C_n(0)&=-4\sum_{j=1}^{(n-1)/2}\frac1{2j(2j+1)}<0,\\
[t^{2n-4}]C_n(t)&=\frac{n2^n(2^n-n-1)}{(n!)^2}>0.
\end{align*}
For $0<t<1$, its sign equals the sign of $Q_{1+t,n}(-1)$.
\end{proposition}
\begin{proof}
The generating function \eqref{eq:MLgen} shows that $g_n(a)$ has the
parity of $n$. For odd $n$, its expansion at zero is
$g_n(a)=2a/n+O(a^3)$, because
$\log((1+w)/(1-w))=2\sum_{j\ge0}w^{2j+1}/(2j+1)$.
Also $g_{n-1}(a)=O(a^2)$ and $h_n(a)=a/n+O(a^2)$.
In \eqref{eq:endpoint-polynomial} the two terms of order $a^2$ cancel,
so $a^3$ divides $\mathcal B_n(a)$. At $a=1$ the values are
$U=2$, $V=2(n-1)$ and $H=1$, giving $\mathcal B_n(1)=0$.
Thus division by $(a-1)a^3$ is exact.

The leading coefficients of $U,V,H$ as polynomials in $a$ are,
respectively, $2^n/n!$, $(n-1)2^{n-1}/(n-1)!$, and $1/n!$.
Substitution in \eqref{eq:endpoint-polynomial} gives the stated leading
coefficient, which is positive since $2^n>n+1$ for $n\ge3$.
The first-order odd-degree expansion in Theorem~\ref{thm:odd}, together
with $h_n(1)=1$, gives the constant coefficient. The sign assertion follows
from $4h_n(1+t)^2>0$ and $t(1+t)^3>0$.
\end{proof}

\begin{proposition}[Finite exact endpoint certification]\label{prop:odd-finite}
For each odd $n$ with $3\le n\le129$, $Q_{\alpha,n}(-1)$ has exactly
one zero $\alpha_n\in(1,2)$. Moreover,
\[
\alpha_{n+2}<\alpha_n\qquad(n=3,5,\ldots,127).
\]
This proposition makes no assertion about the minimum of $Q$ on $[-1,1]$
in degrees exceeding the classifications already proved.
\end{proposition}
\begin{proof}
We specify an exact integer-arithmetic certificate. Put
$G_n(a)=n!g_n(a)$ and $J_n(a)=(a)_n$. The recurrences are
\begin{align*}
G_0=1,\quad G_1=2a,&\qquad
G_{n+1}=2aG_n+n(n-1)G_{n-1},\\
J_0=1,&\qquad J_{n+1}=(a+n)J_n.
\end{align*}
In \eqref{eq:endpoint-polynomial}, replace $U,V,H$ by
$G_n,n(n-1)G_{n-1},J_n$; the result is $(n!)^2\mathcal B_n(a)$.
Divide by $a^3$, substitute $a=1+t$, and divide by $t$.
Every operation is an exact polynomial operation and yields
$q_n(t)=(n!)^2 C_n(t)\in\mathbb Z[t]$.

The accompanying \texttt{verify\_odd\_endpoints.py} implements these
operations with integer coefficient lists. For all 64 stated degrees it
verifies that $q_n(0)<0$, every nonconstant coefficient is strictly
positive, and $q_n(1)>0$. All coefficient lists and rational root brackets
are retained in \texttt{odd\_endpoint\_certificates.json}.
Consequently $q_n'(t)>0$ for $t\ge0$, and the intermediate value theorem
gives exactly one zero in $(0,1)$.

For each consecutive pair the same calculation verifies that the constant
coefficient of
\[
[-q_n(0)]q_{n+2}(t)-[-q_{n+2}(0)]q_n(t)
\]
is zero and every nonconstant coefficient is strictly positive.
At the zero $t_n>0$ of $q_n$ it follows that $q_{n+2}(t_n)>0$.
Strict increase of $q_{n+2}$ gives $t_{n+2}<t_n$.
This proves the finite statement by reproducible exact certificates;
no numerical root-finding or extrapolation in $n$ is used.
\end{proof}

\section{An explicit all-degree region of whole-interval positivity}
The following result controls the entire interval, and is therefore stronger
than endpoint positivity. It remains a sufficient, non-sharp parameter condition.

\begin{theorem}\label{thm:explicit-range}
Let $n\ge3$ and $S_n=\sum_{j=2}^n(j+1)^{-1}=H_{n+1}-3/2$, where
$H_m=\sum_{j=1}^m1/j$. If
\begin{equation}\label{eq:explicit-region}
2-\frac1{20S_n}\le\alpha\le2,
\end{equation}
then
\begin{equation}\label{eq:explicit-Qbound}
Q_{\alpha,n}(x)\ge\frac{20861}{76000}\frac{n-1}{n+1}>0
\qquad(-1\le x\le1).
\end{equation}
In this region both mapping assertions in Theorem~\ref{thm:criterion} hold.
\end{theorem}
\begin{proof}
Write $\epsilon=2-\alpha$. The coefficient recurrence gives
\[
\frac{c_{j+1}}{c_j}
=\frac{(j-\alpha)(n-j)}{(j+1)(n+\alpha-1-j)}<1
\quad(2\le j<n)
\]
when $1<\alpha<2$. At $\alpha=2$ use the quadratic explicitly.
As $\sum_{j=2}^n c_j=A-1$, the correlations of $F$ obey
\[
d_k=-Ac_{k+1}+\sum_{j=2}^{n-k}c_jc_{j+k}
\le-Ac_{k+1}+(A-1)c_{k+1}=-c_{k+1}\le0.
\]
Put $a_k=-kd_k\ge0$. The bound $|U_{k-1}(x)|\le k$ gives
\begin{equation}\label{eq:dominance}
Q(x)\ge a_1-\sum_{k=2}^{n-1}ka_k=2a_1-Q(1).
\end{equation}
Since $S_n\ge7/12$, hypothesis \eqref{eq:explicit-region} gives
$\epsilon\le3/35<1/10$, so $\alpha\ge19/10$.
Using $n\ge3$ and $\alpha\le2$, we have
\[
A\ge\frac{57}{40},\qquad
c_2=\frac{\alpha(\alpha-1)n(n-1)}
{2(n+\alpha-1)(n+\alpha-2)}
\ge\frac{171}{200}\frac{n-1}{n+1},\qquad
c_3\le\frac\epsilon3c_2.
\]
Also $A-1\le1$, and hence
\[
a_1\ge Ac_2-(A-1)c_3
\ge c_2\left(A-\frac\epsilon3\right)
\ge\frac{167}{120}c_2,
\qquad
2a_1\ge\frac{9519}{4000}\frac{n-1}{n+1}.
\]
On the other hand,
\[
\delta=\frac2{n+1}\prod_{j=2}^n
\left(1-\frac\epsilon{j+1}\right)^{-1}
\le\frac2{(n+1)(1-\epsilon S_n)}
\le\frac{40}{19(n+1)}.
\]
We used $\prod(1-u_j)\ge1-\sum u_j$ for $u_j\ge0$ with sum below one.
Since $0<\delta\le1$, \eqref{eq:Qplus} gives
$Q(1)\le\delta(n-1)\le40(n-1)/[19(n+1)]$.
Subtracting in \eqref{eq:dominance} proves \eqref{eq:explicit-Qbound}, since
$9519/4000-40/19=20861/76000$.
\end{proof}

\begin{corollary}\label{cor:simple-range}
For every $n\ge2$, both mapping assertions hold if
$2-1/(6n)\le\alpha\le2$.
\end{corollary}
\begin{proof}
For $n=2$ use the exact classification. For $n\ge3$,
$S_n\le1/3+(n-2)/4=n/4-1/6<3n/10$.
Thus $20S_n<6n$, and the stated range lies inside
\eqref{eq:explicit-region}.
\end{proof}

\begin{remark}\label{rem:limitation}
Estimate \eqref{eq:dominance} cannot by itself prove the unrestricted
even-degree assertion. For fixed $1<\alpha<2$,
$\delta\sim\Gamma(\alpha+1)n^{1-\alpha}$, and therefore
$Q(1)\sim\Gamma(\alpha+1)(\alpha-1)n^{2-\alpha}\to\infty$.
But $a_1\le Ac_2\le\alpha^2(\alpha-1)/2$.
Thus its lower bound tends to $-\infty$ even if the actual minimum remains
positive. A proof beyond this estimate must retain cancellation in the
Chebyshev sum. This observation concerns the method, not a counterexample
to the conjecture.
\end{remark}

\section{General even-degree positivity and the common parameter range}

Write \(P(z)={}_2F_1(-\alpha,-n;1-\alpha-n;z)=\sum_{j=0}^n c_jz^j\),
\(F=P-1\), and \(N=n-1\). At an integral parameter the terminating sum
is taken through its last nonzero upper-parameter term. Let
\[
 \beta_k=-\sum_{j=1}^{n-k}c_jc_{j+k},\qquad
 Q_{\alpha,n}(x)=\sum_{k=1}^{N}k\beta_k U_{k-1}(x),
\]
where \(U_{k-1}(\cos\theta)=\sin(k\theta)/\sin\theta\), with endpoint
values given by continuity. The sign problem arises from the identity
\begin{equation}\label{even:eq:boundary}
 \frac{d}{d\theta}|F(e^{i\theta})|^2
 =2\sin\theta\,Q_{\alpha,n}(\cos\theta).
\end{equation}
Indeed, the coefficient of \(2\cos(k\theta)\) in the squared modulus is
\(-\beta_k\).

\begin{theorem}\label{even:main}
For every even integer \(n\ge2\) and every \(1<\alpha\le2\),
\(Q_{\alpha,n}(x)>0\) for \(-1\le x\le1\).
For every integer \(n\ge2\) the same conclusion holds if \(5/4\le\alpha\le2\).
\end{theorem}

An odd degree can fail below \(5/4\). For example, take \(n=3\) and
\(\alpha=11/10\). The coefficients of \(F\) are
\(-33/31,\ 11/217,\ 3/217\). Substitution gives
\(Q_{11/10,3}(-1)=-264/47089\).
The sharp odd-degree parameter classification remains a separate question.

\section{Correlation comparison and the first angular interval}

Throughout the proof for \(1<\alpha<2\), put \(t=\alpha-1\),
\(q_j=(-\alpha)_j/j!\) and \(h_m=(1+t)_m/m!\). Coefficient extraction gives
\[
 h_nP(z)=\coef{n}(1-zy)^\alpha(1-y)^{-\alpha},\qquad
 c_j=q_jh_{n-j}/h_n.
\]
Consequently \(P(1)=0\), \(c_1=-A=-\alpha n/(n+t)\), and
\(\sum_{j=2}^n c_j=A-1\), with \(1<A<\alpha\). The coefficients \(c_j\)
are positive and decreasing for \(2\le j\le n\), since
\[
 \frac{c_{j+1}}{c_j}=u_j\frac{n-j}{n-j+t},
 \qquad u_j=\frac{j-\alpha}{j+1}\quad(2\le j\le n),\qquad c_{n+1}=0.
\]
In particular \(\beta_k\ge [A-(A-1)]c_{k+1}=c_{k+1}>0\).

\begin{lemma}\label{even:ratio}
For \(1\le k<N\),
\[
 \beta_{k+1}<\frac{k-t}{k+2}\,\beta_k .
\]
\end{lemma}
\begin{proof}
Put \(M=n-k-1\ge1\), \(u=u_{k+1}=(k-t)/(k+2)\) and \(g_m=(t)_m/m!\).
Since \(u_j\) increases with \(j\),
\[
 u c_{k+1}-c_{k+2}=\frac{ut\,c_{k+1}}{M+t},\qquad
 u c_{k+j}-c_{k+j+1}\le\frac{ut\,c_{k+j}}{M+1-j+t}
 \quad(2\le j\le M+1).
\]
The \(q_j\) decrease for \(j\ge2\) and \(h_m=(m+t)g_m/t\). Hence
\[
 \frac{c_{k+j}}{c_{k+1}}\frac{M+t}{M+1-j+t}
 \le \frac{g_{M+1-j}}{g_M}.
\]
Expanding \(u\beta_k-\beta_{k+1}\), using \(c_j\le q_j\) for \(j\ge2\),
and applying these bounds gives
\[
 u\beta_k-\beta_{k+1}\ge
 \frac{ut\,c_{k+1}}{M+t}
 \left(A-\frac1{g_M}\sum_{j=2}^{M+1}q_jg_{M+1-j}\right).
\]
The sum is the coefficient of \(y^{M+1}\) in
\(((1-y)^{1+t}-1+(1+t)y)(1-y)^{-t}\).
As \(M+1\ge2\), division by \(g_M\) gives
\(1+t-g_{M+1}/g_M=t+(1-t)/(M+1)<1<A\).
\end{proof}

For \(t\ge1/4\), the sequence \(k^2\beta_k\) is strictly decreasing.
Indeed, \((k+1)^2(k-t)\le k^2(k+2)\) is equivalent to
\(t\ge k/(k+1)^2\), and \(k/(k+1)^2\le1/4\).
Thus \(Q\sin\theta\) is a positive Abel sum of the partial sums of
\(\sum_{k\ge1}\sin(k\theta)/k\). The Fej\'er--Jackson inequality
gives their positivity on \(0<\theta<\pi\) \cite{BW}.
After division by \(\sin\theta\), all these polynomials are nonnegative
at the endpoints by continuity. The coefficient of the first partial sum
is strictly positive, and its normalized value is \(1\) everywhere.
This proves strict positivity on the closed interval for \(1/4\le t<1\).

For arbitrary \(0<t<1\), Lemma~\ref{even:ratio} also shows that
\(k(k+1)\beta_k\) is strictly decreasing, since the ratio of consecutive
terms is less than \((k-t)/k\). A second Abel summation expresses \(Q\)
as a positive linear combination of
\[
 S_i(x)=\sum_{k=1}^i\frac{U_{k-1}(x)}{k+1},\qquad 1\le i\le N .
\]
Explicitly, the coefficient of \(S_i\) is \(b_i-b_{i+1}\) with
\(b_i=i(i+1)\beta_i\) and \(b_{N+1}=0\).
All \(S_i\) are nonnegative when \(-3/4\le x\le1\).
For odd \(i\) this follows from Brown and Wang's Theorem 1 with shift \(1\)
\cite{BW}. Their Theorem 2 gives positivity for every even \(i\ge4\) when
\(0<\theta<\pi-\mu_0\pi/(i+1/2)\), where \(0<\mu_0<1\).
Since \(2\pi/9<\arccos(3/4)\), this range covers
\(0<\theta\le\arccos(-3/4)\). Also \(S_2=1/2+2x/3\ge0\) there,
and \(S_i(1)>0\) directly. The first term \(S_1=1/2\) now gives
\begin{equation}\label{even:eq:bulk}
 Q_{\alpha,n}(x)>0\qquad(-3/4\le x\le1,\quad 0<t<1).
\end{equation}

\section{Integral bounds near the negative real axis}

For \(i\ge0\) and \(s\ge0\) integers, let
\[
 T_{i,s}(x)=\sum_{k=1}^{i-s}\frac{k\,U_{k-1}(x)}{(k+s)(k+s+1)},
 \qquad B_{i,s}=\tfrac12(T_{i,s}+T_{i-1,s})\quad(i\ge1).
\]
An empty sum is zero, so \(T_{i,0}=S_i\) for \(i\ge1\).

\begin{lemma}\label{even:kernels}
For \(-1\le x\le-3/4\), \(S_i>0\) for each odd \(i\), and
\(B_{i,0}>0\) for all \(i\ge2\). On this interval
\[
 T_{i,s}<5S_i\quad(i\ \text{odd},\ s\ge1),\qquad
 B_{i,s}<5B_{i,0}\quad(i\ge2,\ s\ge1).
\]
\end{lemma}
\begin{proof}
Write \(x=\cos\theta=-\cos u\), \(0\le u\le\arccos(3/4)\), and set
\[
 D=1+2r\cos u+r^2,\qquad h=2(1+\cos u),\qquad v=u/\sin u ,
\]
where \(v(0)=1\). Then \(h\ge7/2,\ D=(1-r)^2+hr\ge hr\), and
\(v\le11/10\). For the latter bound, \(\arccos(3/4)<73/100\)
by the fourth-order cosine bound, and \(\sin u\ge u-u^3/6\).

Define \(w_s(r)=r^s((s+1)r-s)\). Its moments satisfy
\[
 \int_0^1 r^{k-1}w_s(r)\,dr=\frac{k}{(k+s)(k+s+1)}.
\]
The infinite geometric sum contributes the same integral to each truncation,
\[
 J_s=\int_0^1\frac{w_s(r)}{D}\,dr
 =\int_0^1\frac{r^s(1-r)(1-r^2)}{D^2}\,dr.
\]
The second identity follows by integrating
\(w_s=-r(r^s(1-r))'\) by parts. Since
\((7/8)(1+r)^2\le D\le(1+r)^2\), we obtain
\begin{align}
 J_0&\ge\int_0^1\frac{r}{(1+r)^2}\,dr
      =\log2-\tfrac12>\tfrac{193}{1000},\label{even:eq:centers}\\
 0\le J_s&\le\frac{64}{49}\int_0^1\frac{r(1-r)^2}{(1+r)^3}\,dr
      =\frac{64}{49}\left(\tfrac72-5\log2\right)<\tfrac1{20}
      \quad(s\ge1).\notag
\end{align}
For the numerical constants, the power series of the inverse hyperbolic
tangent gives \(\log2>2(1/3+1/81+1/1215)>693/1000\).
We will also use
\begin{equation}\label{even:eq:moment}
 \int_0^1 r^{m-1}|1-b(1-r)|\,dr\le \frac1m
 \qquad(m\ge1,\ 0\le b\le m+2).
\end{equation}
Under the probability density \(mr^{m-1}\), the mean square of
\(1-b(1-r)\) is \(1-2b/(m+1)+2b^2/((m+1)(m+2))\le1\).
Cauchy--Schwarz gives \eqref{even:eq:moment}.

\emph{Odd truncations.}
For \(\ell=i-s\ge1\) the finite geometric series yields
\begin{equation}\label{even:eq:tail}
 T_{i,s}=J_s-\int_0^1
 \frac{r^i((s+1)r-s)}{D}\bigl(U_\ell(x)-rU_{\ell-1}(x)\bigr)\,dr .
\end{equation}
For \(s=0\) and odd \(i\), the correction added to \(J_0\) is
\[
 \frac{\sin((i+1)u)}{\sin u}\int_0^1\frac{r^{i+1}}{D}\,dr
 +\frac{\sin(iu)}{\sin u}\int_0^1\frac{r^{i+2}}{D}\,dr.
\]
The elementary bound \(\sin y/y\ge-2/9\) for \(y>0\) gives
\begin{equation}\label{even:eq:odd-base}
 S_i\ge J_0-\frac{2v}{9h}\left(1+\frac{i}{i+2}\right)>0 .
\end{equation}
Here we used \(D\ge hr\); the last inequality follows from
\eqref{even:eq:centers} and \(v/h\le11/35\).
To check the sine bound, on \([\pi,2\pi]\) the minimum occurs at the
unique \(y_0\in(\pi,3\pi/2)\) satisfying \(\tan y_0=y_0\).
Since \(\tan(7\pi/5)=\cot(\pi/10)<10/\pi<7\pi/5\),
one has \(y_0>7\pi/5\), and the minimum is
\(-1/\sqrt{1+y_0^2}>-2/9\). For \(y\ge2\pi\) use \(1/y\le1/(2\pi)\);
on \([0,\pi]\) the sine is nonnegative.

It suffices to consider \(1\le s<i\), since \(T_{i,s}=0\) for \(s\ge i\).
By \eqref{even:eq:moment} and \(D\ge hr\), the integrals of the absolute
coefficient factors multiplying \(U_\ell\) and \(U_{\ell-1}\)
in \eqref{even:eq:tail} are at most \(1/(hi)\) and \(1/(h(i+1))\).
If \(u\le\pi/(i+1)\), both sine terms in the formula for \(S_i-J_0\)
are nonnegative. Using \(|U_j|\le j+1\) and \(\ell\le i-1\) gives
\[
 S_i\ge J_0,\qquad
 T_{i,s}\le J_s+\frac1h\left(\frac{\ell+1}i+
                       \frac{\ell}{i+1}\right)\le J_s+2/h<5J_0 .
\]
If \(u\ge\pi/(i+1)\), then \(|U_j|\le1/\sin u\) and
\[
 T_{i,s}\le J_s+\frac{v}{h\pi}(2+1/i).
\]
Consequently, by \eqref{even:eq:odd-base},
\[
 5S_i-T_{i,s}\ge 5J_0-J_s-\frac{v}{h}
 \left[\frac{10}{9}\left(1+\frac{i}{i+2}\right)
             +\frac{2+1/i}{\pi}\right]>0.
\]
Indeed, the bracket is at most \(26/9\), using
\(1/\pi<1/3\) and \(1/(3i)\le20/(9(i+2))\).
The resulting lower bound exceeds
\(5(193/1000)-1/20-(11/35)(26/9)=89/12600\).

\emph{Adjacent truncations.}
Set \(z=e^{i\theta}\). In the average of consecutive geometric sums
of lengths \(\ell\) and \(\ell-1\), the tail subtracted from
\(z/(1-rz)\) is
\(\tfrac12 r^{\ell-1}z^\ell(1+rz)/(1-rz)\).
Taking imaginary parts, dividing by \(\sin\theta\) and integrating
against \(w_s\,dr\) gives, when \(\ell=i-s\ge1\),
\[
 B_{i,s}=J_s-\frac12\int_0^1
 \frac{r^{i-1}((s+1)r-s)}{D}
 \left[(1-r^2)U_{\ell-1}(x)+2r\cos(\ell\theta)\right]dr .
\]
For \(s=0\), the bound \(|U_{i-1}|\le i\) and \(D\ge hr\) give
\[
 |B_{i,0}-J_0|
 \le\frac1{2h}\int_0^1r^{i-1}[i(1-r^2)+2r]\,dr
 =\frac1h\left(\frac1{i+2}+\frac1{i+1}\right).
\]
For \(1\le s<i\), bound \(1-r^2\le2(1-r)\) and put \(b=s+1\le i\).
The resulting upper bound for \(h|B_{i,s}-J_s|\) is
\[
 \ell\int_0^1r^{i-2}|1-b(1-r)|(1-r)\,dr
 +\int_0^1r^{i-1}|1-b(1-r)|\,dr \le \frac4i .
\]
The second integral is bounded by \eqref{even:eq:moment}. In the first integral,
use \(|1-b(1-r)|\le1+b(1-r)\). The first term is then at most
\(\ell(1+2b/(i+1))/((i-1)i)\le3/i\).
For \(i\ge4\), \(B_{i,0}>0\) by \eqref{even:eq:centers}, and
\[
 5B_{i,0}-B_{i,s}\ge 5J_0-J_s-
 \frac1h\left(\frac5{i+2}+\frac5{i+1}+\frac4i\right)>0.
\]
Using \(i=4\) on the right gives the uniform lower bound \(443/4200\).
For \(i=2\), \(B_{2,0}=1/2+x/3\ge1/6\), and \(B_{2,1}=1/12\).
For \(i=3\),
\[
 B_{3,0}=3/8+2x/3+x^2/2\ge11/72,\quad
 B_{3,1}=(1+x)/6\le1/3,\quad B_{3,2}=1/24 .
\]
Terms with \(s\ge i\) vanish. All formulas at \(x=-1\) follow by
continuity; the positive lower bounds hold at that endpoint as well.
\end{proof}

\section{Pairing the coefficient differences}

\begin{proof}[Completion of the proof of Theorem~\ref{even:main}]
It remains to treat even \(n\), \(0<t\le1/4\), and \(-1\le x\le-3/4\).
Put \(p_i=i(i+1)c_{i+1}\) for \(1\le i\le N\),
\(p_{N+1}=0\), and \(\lambda_i=p_i-p_{i+1}\).
The coefficient ratio gives
\[
 \lambda_i=p_i\frac{tN}{i(N-i+t)}>0\quad(1\le i\le N),\qquad
 \frac{\lambda_{i+1}}{\lambda_i}
 =\frac{i-t}{i+1}\frac{N-i}{N-i-1+t}\quad(1\le i<N).
\]
Both factors in the last product increase with \(i\). Thus for some
\(1\le j\le N\), the sequence \(\lambda_i\) is nonincreasing up to \(j\)
and nondecreasing thereafter. End minima are allowed.

Since \(p_k=\sum_{i=k}^N\lambda_i\), interchanging finite sums in the
definition of \(Q\) gives the exact decomposition
\[
 Q=\sum_{i=1}^N\lambda_i K_i,\qquad
 K_i=A S_i-\sum_{s=1}^{N}c_{s+1}T_{i,s}.
\]
Indeed the coefficient of \(U_{k-1}\) on the right is
\(k(Ac_{k+1}-\sum_{s=1}^{N-k}c_{s+1}c_{k+s+1})=k\beta_k\).
Because \(1<A<1+t\le5/4\),
\(A-5\sum_{s=1}^N c_{s+1}=5-4A>0\). Lemma~\ref{even:kernels} therefore gives
\[
 K_i>0\quad(i\ \text{odd}),\qquad K_i+K_{i-1}>0\quad(2\le i\le N).
\]
Now \(N\) is odd. Pair each even \(i\le j\) with \(i-1\), and each
even \(i>j\) with \(i+1\). These odd partners are distinct, and each
partner \(a\) satisfies \(\lambda_a\ge\lambda_i\).
Each pair contributes
\(\lambda_i(K_i+K_a)+(\lambda_a-\lambda_i)K_a>0\).
Every unpaired index is odd and contributes positively. This includes
\(N=1\), where the sum has a single positive term.
Together with \eqref{even:eq:bulk} and the result for \(t\ge1/4\), this
proves the theorem for \(1<\alpha<2\). Finally, at \(\alpha=2\),
\(F(z)=-2nz/(n+1)+(n-1)z^2/(n+1)\), so
\(Q_{2,n}=2n(n-1)/(n+1)^2>0\).
\end{proof}

\section{Consequences for Problem 3.1}

\begin{corollary}
In the parameter ranges of Theorem~\ref{even:main}, \(F\) maps \(\D\)
conformally and injectively onto a domain circularly symmetric about
the positive real axis. For \(z\in\D\) with \(\ipart z>0\),
\[
 \ipart\frac{z\,{}_2F_1(1-\alpha,1-n;2-\alpha-n;z)}
 {{}_2F_1(-\alpha,-n;1-\alpha-n;z)-1}>0.
\]
\end{corollary}
\begin{proof}
Differentiating the coefficient formula for \(h_nP(z)\) at \(z=1\)
gives \(P'(1)=-\alpha/h_n=-\delta<0\). On \(|z|\le1\),
\(\rpart(-F'(z))\ge A-\sum_{j\ge2}jc_j=\delta\).
Integration on a line segment proves injectivity on the closed disk.
Also \(|F(z)/z|\ge A-\sum_{j\ge2}c_j=1\). For
\(R=zF'/F\), with \(R(0)=1\), it follows that
\[
 |R-1|\le\sum_{j=2}^n (j-1)c_j=1-\delta,\qquad \rpart R\ge\delta .
\]
The angular derivative of the argument of \(F(e^{i\theta})\) is
\(\rpart R(e^{i\theta})>0\). The simple boundary curve is thus a radial
graph about zero. By injectivity and conjugation symmetry its image
of the open upper semicircle lies in the lower half-plane (the sign
near the origin is fixed by \(F'(0)<0\)). Its argument runs from
\(-\pi\) to \(0\), since \(F(1)=-1\) and \(F(-1)\ge1\).
Equation~\eqref{even:eq:boundary} shows that its radius increases strictly
along this arc. By reflection, the intersection of the image domain
with each circle about zero is empty, the full circle, or an arc centered
at the positive real point. This is the circular symmetry of \cite{ABS}.

The function \(-\ipart R\) is harmonic in the upper half-disk and
continuous up to its boundary. It vanishes on the real diameter. On the
open upper semicircle, logarithmic differentiation of the modulus gives
\[
 -\ipart R(e^{i\theta})=
 \frac{\sin\theta\,Q_{\alpha,n}(\cos\theta)}{|F(e^{i\theta})|^2}>0 .
\]
The strong minimum principle makes it positive throughout the open
upper half-disk. Since \(F'=-A\,{}_2F_1(1-\alpha,1-n;2-\alpha-n;z)\),
the claimed imaginary part equals \(-\ipart R/A>0\).
\end{proof}

\section{Sharp odd-degree thresholds and the sign polynomial}
\begin{theorem}\label{odd:thm}
For every odd \(n\ge3\), there is a unique \(\alpha_n\in(1,5/4)\) such that,
within \(1<\alpha\le2\), each of Problem 3.1(b) and (c) of \cite{ABS}
holds exactly on \([\alpha_n,2]\).
\end{theorem}

Set \(t=\alpha-1,\ a=1+t,\ N=n-1\). Write
\[
 P(z)={}_2F_1(-a,-n;1-a-n;z)=\sum_{j=0}^n c_jz^j,\quad F=P-1,\quad
 A=-c_1=\frac{an}{n+t}.
\]
All sums in \(P\) are terminating. Put
\[
 \beta_k=-\sum_{j=1}^{n-k}c_jc_{j+k},\qquad
 Q(x)=Q_{a,n}(x)=\sum_{k=1}^{N}k\beta_k U_{k-1}(x),
 \qquad U_{k-1}(\cos\theta)=\frac{\sin(k\theta)}{\sin\theta}.
\]
Endpoint values are obtained by continuity. The Fourier expansion gives
\begin{equation}\label{odd:ang}
 \frac{d}{d\theta}|F(e^{i\theta})|^2=2\sin\theta\,Q(\cos\theta).
\end{equation}
Both properties in the theorem are equivalent to \(Q\ge0\) on \([-1,1]\).
For completeness, let \(h_m=(a)_m/m!\) and \(q_j=(-a)_j/j!\). Then
\[
 c_j=q_j h_{n-j}/h_n,\qquad
 h_n P(z)=[w^n](1-zw)^a(1-w)^{-a}.
\]
Thus \(P(1)=0,\ P'(1)=-a/h_n=-\delta<0,\ c_j\ge0\) for \(j\ge2\),
and \(\sum_{j=2}^n c_j=A-1\). It follows that
\(\Rea(-F')\ge\delta\) and \(|F(z)/z|\ge1\) on \(|z|\le1\).
Integration along line segments proves injectivity there. For \(R=zF'/F\),
with \(R(0)=1\), we have
\(|R-1|\le\sum_{j=2}^n(j-1)c_j=1-\delta\).
The simple boundary is a radial graph, whose argument increases strictly.
Reflection and injectivity send the upper half-disk to the lower half-plane,
as seen from \(F'(0)<0\). On the upper semicircle the image argument runs
from \(-\pi\) to zero. Circular symmetry about the positive real axis is
therefore equivalent to the boundary radius increasing weakly along that
semicircle, which is precisely \(Q\ge0\). Also
\(-\Ima R=\sin\theta\,Q/|F|^2\) on this arc. In (c) the imaginary part
equals \(-\Ima R/A\). Its harmonicity, zero values on the diameter, and
nonconstancy (\(R=1-c_2z/A+O(z^2)\)) give the equivalence by the minimum
principle and continuity. This also explains why the threshold is included.

\subsection{Reduction to a short arc}
For \(0<t<1\), \(c_2,\ldots,c_n\) are positive and decreasing.
Consequently \(\beta_k\ge c_{k+1}>0\). In fact
\begin{equation}\label{odd:ratio}
 \beta_{k+1}<\frac{k-t}{k+2}\beta_k\qquad(1\le k<N).
\end{equation}
To verify this put \(M=n-k-1\), \(v=(k-t)/(k+2)\) and \(g_j=(t)_j/j!\)
in this paragraph. The coefficient ratio is
\[
 c_{j+1}/c_j=\frac{j-a}{j+1}\frac{n-j}{n-j+t}\quad(j\ge2),\qquad c_{n+1}=0 .
\]
The first factor increases with \(j\). Thus
\(v c_{k+1}-c_{k+2}=vt c_{k+1}/(M+t)\), whereas
\(v c_{k+j}-c_{k+j+1}\le vt c_{k+j}/(M+1-j+t)\) for \(2\le j\le M+1\).
Since \(q_j\) decreases for \(j\ge2\), and \(h_m=(m+t)g_m/t\),
\[
 \frac{c_{k+j}}{c_{k+1}}\frac{M+t}{M+1-j+t}\le\frac{g_{M+1-j}}{g_M}.
\]
Use \(c_j\le q_j\) to conclude that
\(v\beta_k-\beta_{k+1}\ge vt c_{k+1}(A-D)/(M+t)\), where
\[
 D=\frac{\sum_{j=2}^{M+1}q_jg_{M+1-j}}{g_M}
   =1+t-\frac{g_{M+1}}{g_M}
   =t+\frac{1-t}{M+1}<1<A.
\]
The middle equality follows by taking the coefficient of \(w^{M+1}\) in
\(((1-w)^{1+t}-1+(1+t)w)(1-w)^{-t}\).

When \(1/4\le t<1\), \eqref{odd:ratio} makes \(k^2\beta_k\) strictly decreasing,
since \(k/(k+1)^2\le1/4\). Abel summation and the Fej\'er--Jackson
inequality for \(\sum_{k=1}^j\sin(k\theta)/k\) now give \(Q>0\)
on \([-1,1]\). Indeed, after division by \(\sin\theta\), each partial sum
is nonnegative at the endpoints by continuity and the first one is the
positive constant \(1\). At \(t=1\), directly \(Q=2n(n-1)/(n+1)^2\).

For every \(0<t<1\), \eqref{odd:ratio} also makes \(k(k+1)\beta_k\) strictly
decreasing. Hence \(Q\) is a positive linear combination of
\[
 S_i(x)=\sum_{k=1}^i\frac{U_{k-1}(x)}{k+1}.
\]
These sums are nonnegative on \([-3/4,1]\). For odd \(i\) apply
Brown and Wang \cite[Theorem 1]{BW} with shift \(1\). For even \(i\ge4\)
their Theorem 2 gives positivity for \(0<\theta<\pi-\mu_0\pi/(i+1/2)\),
with \(\mu_0<1\). Use \(2\pi/9<\arccos(3/4)\).
Also \(S_2=1/2+2x/3\) and \(S_i(1)>0\). Since \(S_1=1/2\), we have proved
\begin{equation}\label{odd:cap}
 Q(x)>0\quad(-3/4\le x\le1),\qquad
 Q(x)>0\quad(-1\le x\le1,\ t\ge1/4).
\end{equation}
On the remaining interval put \(x=-\cos u,\ 0\le u\le u_0=\arccos(3/4)\).
Throughout, \(\sincarc\le1.1\), by \(u_0<0.73\) and
\(\sin u\ge u-u^3/6\).

\section{A uniform comparison for \texorpdfstring{odd \(n\ge129\)}{odd indices starting at 129}}
The estimates in this section are for every \(0\le t\le1/4\) and every
point on the remaining arc. Quotients at \(t=0\) or \(u=0\) have their
continuous values. Decimal bounds are terminating rational numbers.
Define
\[
 d=\frac{N}{N+t},\qquad
 \rho=\frac{B(N,1+t)}{B(N+t,1-t)}
 =\frac{\Gamma(1+t)\Gamma(N)\Gamma(N+1)}
 {\Gamma(1-t)\Gamma(N+t)\Gamma(N+1+t)} .
\]
We shall prove
\begin{equation}\label{odd:majorclaim}
 \partial_t\left(\frac{Q_{1+t,n}(-\cos u)}{A^2t\rho}\right)>0
 \qquad(N\ge128,\quad N\ {\rm even}).
\end{equation}

\subsection{Exact decomposition}
Let \(Y\sim{\rm Beta}(N+t,1-t)\), \(Z\sim{\rm Beta}(N,1+t)\).
For \(|r|\le1,\ |\arg r|\le u_0\), use principal powers and set
\[
 g(r)=\frac d{1+r}\E(1+r/Y)^t,\qquad
 h(r)=\frac d{1+r}\E(1+rZ)^{-t}.
\]
Then
\begin{equation}\label{odd:beta}
 \frac{P''(-r)}{At}=g(r)-\rho r^{N+t}h(r).
\end{equation}
Here the sign uses \(N\) even. Indeed, termwise beta integration represents
\(P''(-r)\) as a positive constant times
\(\int_0^1 v^{-t}(1-v)^t[1-(1+r)v]^{N-1}dv\).
The coefficient ratios, or direct evaluation of each beta integral, give
the hypergeometric coefficients of \(P''\).
For real \(r>0\) substitute \(y=1-(1+r)v\) and split at \(y=0\).
On the negative part rescale \(y=-rs\). The two integrals left after
the common factor \(1/(1+r)\) are
\[
 \int_0^1 y^{N-1}(y+r)^t(1-y)^{-t}dy,\qquad
 -r^{N+t}\int_0^1 s^{N-1}(1-s)^t(1+rs)^{-t}ds .
\]
Normalizing at \(r=0\) uses \(P''(0)/(At)=d\) and yields \eqref{odd:beta}.
Analytic continuation to \(\Rea r>0\) gives the stated sector.

For \(r=e^{-iu}\) let \(y=1+t y_1,\ b=1+t b_1\), where
\[
 y_1=r\int_0^1g(rs)ds,\qquad b_1=r\int_0^1(1-s)g(rs)ds.
\]
Put \(H_j=n\int_0^1s^{n-1+t}(1-s)^{j-1}h(rs)ds\) for \(j=1,2\).
Integrating \eqref{odd:beta} once and twice gives
\[
 -F'(-r)/A=y-\frac{t\rho}{n}r^{n+t}H_1,\qquad
 F(-r)/(Ar)=b-\frac{t\rho}{n}r^{n+t}H_2.
\]
Since \(Q=-\Ima(zF'\overline F)/\sin u\) for \(z=-r\), expansion yields
\begin{align}
 \frac{Q}{A^2t\rho}
 &=\frac C\rho+\frac{\Ima(r^{n+t}K)}{n\sin u}
       -\frac{t\rho}{n^2}\frac{\Ima(H_1\overline{H_2})}{\sin u},
 \label{odd:split}\\
 C&=-\frac{\Ima(y_1-b_1+t y_1\overline{b_1})}{\sin u},
 \qquad K=H_1\bar b-H_2\bar y .\notag
\end{align}

\subsection{The limiting integral}
Replacing \(g\) by \(g_\infty(r)=(1+r)^{t-1}\) gives \(C_\infty\).
It corresponds to the limiting function \(P_\infty(z)=(1-z)^a\), with
\(A\) replaced by \(a\). Its exact integral is
\begin{equation}\label{odd:limitC}
 C_\infty=\frac{\sin(\pi t)}{\pi t a^2}
 \int_0^1
 \left(\frac{1-s}{s}\right)^t
 (1-s)\frac{1-(1-s)^a}{s}
 \frac{1-s^2}{(1+2s\cos u+s^2)^2}\,ds .
\end{equation}
For \(k\ge1\) the beta integral gives the coefficient representation
\[
 q_{k+1}=\frac{\sin(\pi t)}{\pi}\int_0^1s^{k-1}s^{-t}(1-s)^{1+t}\,ds.
\]
The correlation acquires the factor
\(a-\sum_{j\ge1}q_{j+1}s^j=(1-(1-s)^a)/s\).
Finally sum \(\sum_{k\ge1} k s^{k-1}U_{k-1}(x)=(1-s^2)/(1-2sx+s^2)^2\).
One may first insert a factor \(\lambda^k,\ 0<\lambda<1\), and let
\(\lambda\uparrow1\). On this arc the summed kernels are bounded, so
dominated convergence applies.

This integral is smallest at \(u=0\). Evaluating the derivative expression
for \(P_\infty\) there yields
\[
 C_\infty(t,0)=\frac{2^{t-1}(2^{1+t}-2-t)}{(1+t)t}
 \ge\log2-\tfrac12>0.193 .
\]
The inequality follows by expanding \(2^{1+t}\) to order two and using
\((\log2)^2\ge2\log2-1\).
Also
\begin{equation}\label{odd:ct}
 \partial_t C_\infty\ge-1.36 C_\infty .
\end{equation}
Indeed, the positive integrand in \eqref{odd:limitC}, divided by \((1-s)^2\),
decreases in \(s\). The factor \((1-(1-s)^a)/s\) decreases by concavity
of \(1-(1-s)^a\). The factor \((1+s)/(1+2s\cos u+s^2)^2\) decreases
by differentiation since \(\cos u\ge3/4\). The remaining factor is
\(((1-s)/s)^t\). By the covariance inequality for two decreasing
functions, the mean of \(\log((1-s)/s)\) under the normalized integrand
is at least its mean under density \(3(1-s)^2\), which is \(3/2\).
The logarithmic derivative of \(1-(1-s)^a\) is positive.
The prefactor has logarithmic derivative
\(\pi\cot(\pi t)-1/t-2/a\ge\pi-4-2\); use
\(\sin(\pi t)\le\pi t\) to see the first difference decreases.
Combining these bounds gives \eqref{odd:ct}.

\subsection{Explicit error bounds}
We give the constants to make the beginning of the uniform range verifiable.
Subscripts \(r,t,u\) below denote derivatives. On the whole radial sector
used in \eqref{odd:beta}, with \(h_\infty(r)=(1+r)^{-1-t}\), one has
\begin{align}
 |g-g_\infty|&\le\epsilon=\frac{0.5}{N-2},&
 |g_t-g_{\infty,t}|&\le\eta=\frac5{N-2},\label{odd:gh}\\
 |h-h_\infty|&\le1/N,&
 |h_t-h_{\infty,t}|&\le7/N,\notag\\
 |h|&\le1,\quad |h_r|\le1.25,& |h_{rt}|&\le5.\notag
\end{align}
Here are details. Put \(w=r/(1+r),\ V=(1-Y)/Y,\ W=1-Z\), so that
\(\Rea w\ge0,\ |w|\le\sqrt{2/7}<0.54\). After taking out \(d g_\infty\)
and \(d h_\infty\), the expectations left are
\(L=\E(1+wV)^t\) and \(M=\E(1-wW)^{-t}\), respectively. Beta moments give
\[
 \E V\le1/(N-1),\quad \E V^2\le2/(N-2)^2,\qquad
 \E W\le1.25/N,\quad \E W^2\le3/N^2 .
\]
Parameter differentiation of each expectation adds its covariance with
the logarithmic derivative of its density. Constants disappear from
covariances. For \(Y\) the relevant variable is \(\log(Y/(1-Y))\),
whose standard deviation is at most \(1.8\). For \(Z\) it is \(\log(1-Z)\),
whose standard deviation is at most \(\sqrt2\). In fact their variances are
\(\psi_1(N+t)+\psi_1(1-t)\) and \(\psi_1(1+t)-\psi_1(N+1+t)\);
differentiate the beta normalizer twice and use
\(\psi_1(v)=\sum_{j\ge0}(v+j)^{-2}\le v^{-2}+v^{-1}\) \cite{DLMF}.
The bounds on logarithms and moments also justify differentiation under
the integrals, including the one-sided endpoint limits.

On \(\Rea z\ge1\) we have
\(|(z^t)'|\le t\) and \(|(z^t\log z)'|\le2\), where the primes are
complex derivatives. For the latter use
\(|z|^{t-1}(1+t\log|z|+t\pi/2)\le2\).
Hence \(|L-1|\le t/(N-1)\) and
\[
 |L_t|\le2/(N-1)+1.8t\sqrt2/(N-2)<3/(N-2).
\]
Similarly \(|(1-wW)^{-t}-1|\le2tW\) and
\(|(1-wW)^{-t}\log(1-wW)|\le2W\) since \(|w|\le0.54\).
Thus \(|M-1|\le2.5t/N\) and
\(|M_t|\le(2.5+2t\sqrt6)/N<4/N\).
Since \(|d-1|\le t/N,\ |d_t|\le1/N\) and
\(|\log(1+r)|\le |r|\le1\), this proves the first four bounds in
\eqref{odd:gh}. For the last three use the original expression
\(h=d(1+r)^{-1}\E f,\ f=(1+rZ)^{-t}\).
We have \(|f|\le1,\ |f_r|\le t,\ |f_t|\le1,\ |f_{rt}|\le1+t\).
After differentiating the density this gives
\(|(\E f)_t|\le1+\sqrt2\),
\(|(\E f)_{rt}|\le1+t+t\sqrt2\).
The product rule gives \(|h_{rt}|\le (1+t)/N+1+\sqrt2+1+t+t\sqrt2<5\).

Every function evaluated at \(r=e^{-iu}\) in \eqref{odd:split} is real at
\(u=0\). In particular an imaginary part divided by \(\sin u\) is bounded
in modulus by \(1.1\) times the supremum of the angular derivative of its
numerator. For a function \(f\) on the arc use
\(\|f\|_*=\max(\sup|f|,\sup|f_u|)\).
The maps \(g\mapsto y_1,b_1\) send a radial sup bound \(M_0\) to
arc bounds \(M_0,\ M_0/2\) respectively in this norm. Indeed their
\(r\)-derivatives are \(g(r)\) and \(\int_0^1s g(rs)ds\).
The same bounds hold with \(g_t\) as input.
Now \(|g|\le1.01,\ |g_t|\le1.05\), and their limiting analogues are
bounded by \(1\). Applying the product rule to \(y_1\overline{b_1}\),
its difference from its limit has \(\|\cdot\|_*\le2.02\epsilon\);
the \(t\)-derivative of that difference has norm at most
\(2.02\eta+2.1\epsilon\). For example
\(\|f_1f_2\|_*\le2\|f_1\|_*\|f_2\|_*\), and one can expand the difference
as \((y_1-y_{1,\infty})\overline{b_1}
+y_{1,\infty}\overline{(b_1-b_{1,\infty})}\).
The corresponding bounds on \(y_1-b_1\) are \(1.5\epsilon,1.5\eta\).
Substitution in \eqref{odd:split} therefore gives
\begin{equation}\label{odd:Cerr}
 |C-C_\infty|\le\frac{1.12}{N-2},\qquad
 |C_t-C_{\infty,t}|\le\frac{13}{N-2}.
\end{equation}

Put \(\Lambda=-\partial_t\log\rho\). Gamma recurrence gives
\[
 \Lambda=\psi(1+t)-\psi(1-t)+
 \sum_{j=1}^{N-1}\frac1{j+t}+\sum_{j=1}^N\frac1{j+t}.
\]
Since \(\psi\) increases, integral comparison shows
\(\Lambda\ge2\log(N/1.25)>9.25\) for \(N\ge128\).
Also \(\Lambda\le2n\), since the difference of digammas is at most
\(2t\sup_{v\ge3/4}\psi_1(v)<2\).
In particular \(0<\rho\le\rho(0)=1\).
Equations \eqref{odd:ct} and \eqref{odd:Cerr} give
\begin{equation}\label{odd:major}
 \partial_t(C/\rho)\ \ge\
 \frac{0.193(\Lambda-1.36)-(13+1.12\Lambda)/(N-2)}{\rho}>1.33 .
\end{equation}
For the last step the numerator increases with \(\Lambda\), and it exceeds
\(1.33\) already at \(N=128,\ \Lambda=9.25\).

\subsection{The oscillating terms}
For explicit control of \(K\) the following are upper bounds for the
indicated moduli, uniform on the arc.
\[
\begin{array}{c|rrrr}
 f & |f| & |f_u| & |f_t| & |f_{ut}|\\ \hline
 y   &1.26&0.26&1.30&1.30\\
 b   &1.13&0.13&0.65&0.65\\
 H_1 &1&1.25&1.08&5.1\\
 H_2 &1/n&1.25/n&1.08/n&5.1/n
\end{array}
\]
The first two rows follow from the primitive bounds used for \eqref{odd:Cerr}.
For the last two, differentiate the defining integrals using \eqref{odd:gh} and
\(|h_t|\le1+7/N\). Weight differentiation costs at most
\(n\int_0^1 s^{n-1}(-\log s)ds=1/n\), and with the extra factor \(1-s\)
it costs \(1/n-n/(n+1)^2\le2/n^2\).
At the real point \(r=1\), averaging near \(s=1\) also gives
\[
 |H_1(1)-2^{-1-t}|<3/N,\quad
 |H_{1,t}(1)+(\log2)2^{-1-t}|<14/N ,
\]
where here \(H_j(1)\) means evaluation at \(r=1\). For the first inequality
the errors are at most \(1/N+1.25/n+t/n\), from \eqref{odd:gh}, variation in
\(r\), and the mass \(n/(n+t)\). For the second they are at most
\(7/N+5/n+1.06t/n+1/n\).
Writing \(k=K|_{r=1}\), we conclude
\[
 |k_t|\le(0.347+14/N)1.13+(0.5+3/N)0.65
             +(1.08\cdot1.26+1.30)/n<0.89 .
\]
The table and product rule give \(|K|\le1.15,\ |K_{ut}|\le8\).
Subtract the real number \(k_t\) from \(K_t\) and use
\(|K_t-k_t|\le8u\). The absolute \(t\)-derivative of the second term
of \eqref{odd:split} is bounded by
\[
 1.1\left[(1+t/n)0.89+(8+1.15)/n\right]<1.07 .
\]
Here \(|\sin((n+t)u)|\le(n+t)u\), and differentiating the phase costs \(u\).
The modulus of the \(t\)-derivative of the last term in \eqref{odd:split} is
at most
\[
 \frac{1.1}{n^3}\bigl[2.5(1+t\Lambda)+13t\bigr]<0.001 .
\]
Indeed the table bounds \(|(H_1\bar H_2)_u|\) and
\(|(H_1\bar H_2)_{ut}|\) by \(2.5/n\) and \(13/n\).
These estimates and \eqref{odd:major} prove \eqref{odd:majorclaim}, including
the limits at \(u=0\) and \(t=0\).

\section{An exact certificate for \texorpdfstring{odd \(3\le n\le127\)}{odd indices from 3 to 127}}
Here \(2\le N\le126\) is even. We prove strict parameter monotonicity
using the positive normalizer \(A p_N\), where
\(p_i=i(i+1)c_{i+1}\). The finite calculation concerns only rational
functions of \(t\); the arc is handled analytically.

\subsection{Pairing sine sums}
For \(x=-\cos u\) with \(0\le u\le u_0\), the odd-indexed \(S_a\)
are positive. Brown--Wang gives this for \(u>0\). At \(u=0\) the finite
alternating sum \(\sum_{k=1}^a(-1)^{k-1}k/(k+1)\) is positive for odd \(a\),
by grouping from \(k=2\). If an even \(i\) has an adjacent odd index \(a\),
then throughout this arc
\begin{equation}\label{odd:pair}
 S_i+\tfrac45 S_a>0 .
\end{equation}
To prove the inequality put \(D=1+2s\cos u+s^2,\ H=2(1+\cos u)\ge7/2\)
and \(J=\int_0^1s/D\,ds\). We have
\[
 0.193<J,\qquad J\le\tfrac87(\log2-\tfrac12),\qquad D\ge Hs,
\]
by \((7/8)(1+s)^2\le D\le(1+s)^2\).
Using \(1/(k+1)=\int_0^1s^kds\), summing the geometric series gives
\[
 S_a=J-\int_0^1 \frac{s^{a+1}}D(U_a-sU_{a-1})ds .
\]
Thus \(S_a\le J+2/H<0.8\) by \(|U_k|\le k+1\).
Averaging consecutive series, for \(j\ge2\),
\[
 \frac{S_j+S_{j-1}}2=J-\frac12\int_0^1\frac{s^{j}}{D}
   \big[(1-s^2)U_{j-1}+2s\cos(j(\pi-u))\big]ds .
\]
Its difference from \(J\) has modulus at most
\(H^{-1}((j+2)^{-1}+(j+1)^{-1})\).
For \(j=\max(i,a)\ge4\), twice this average exceeds
\(0.386-(4/7)(1/6+1/5)>0.16\), whereas \(S_a/5<0.16\).
For \(j=2\) the average is \(1/2+x/3\ge1/6\); for \(j=3\) it equals
\(3/8+2x/3+x^2/2\ge11/72\). This proves \eqref{odd:pair}.

\subsection{Rational identities and interval verification}
Put \(R_i=p_i/p_N\) for \(i\le N\), \(R_{N+1}=0\),
\(L_i=R_i-R_{i+1}\), \(d_s=c_{s+1}/A\), and
\(\omega_{i,s}=i(i+1)/((i+s)(i+s+1))\).
With \(D_i=i(i+1)\beta_i/(A p_N)\), \(D_{N+1}=0\), we have
\[
 D_i=R_i-\sum_{s=1}^{N-i}d_s\omega_{i,s} R_{i+s},\qquad
 \frac{Q}{A p_N}=\sum_{i=1}^N(D_i-D_{i+1})S_i,\qquad D_N=1 .
\]
These ratios have finite continuous extensions to \(t=0\).
Set \(w_i=(D_i-D_{i+1})'\) for \(i<N\), with prime denoting
differentiation in \(t\). With \(j=i+s\) and \(R'_{N+1}=0\),
\begin{align}
 w_i=L_i'&-\sum_{s=1}^{N-i}\omega_{i,s}(d_s'L_j+d_s L_j')\notag\\
 &+\sum_{s=1}^{N-i-1}
 \frac{2s(i+1)}{j(j+1)(j+2)}(d_s' R_{j+1}+d_s R_{j+1}').\label{odd:weights}
\end{align}
This follows by subtracting the formulas for \(D_i,D_{i+1}\) and using
\(\omega_{i+1,s}-\omega_{i,s}=2s(i+1)/(j(j+1)(j+2))\).

The accompanying program \texttt{verify\_odd\_threshold.cpp} verifies on
the entire closed interval \(0\le t\le1/4\) that
\begin{equation}\label{odd:finitecheck}
 w_i>0\ (1\le i<N),\qquad w_{a(i)}-\tfrac45w_i>0\ (i\ {\rm even},\,i<N),
\end{equation}
where \(a(i)=i-1\) when \(2i\le N\) and \(a(i)=i+1\) otherwise.
We specify the recurrence so the computation can be reproduced directly.
Start \(R_N=L_N=1,\ R_N'=L_N'=0,\ B_N=0\). For \(i=N-1,\ldots,1\) set
\[
 \ell_i=\frac{N R_{i+1}}{(N-i)(i-t)},\quad
 B_i=B_{i+1}+(i-t)^{-1}+(N-i+t)^{-1}.
\]
Then \(L_i=t\ell_i,\ L_i'=\ell_i[1+t(B_{i+1}+(i-t)^{-1})]\) and
\[
 R_i=R_{i+1}\frac{i}{i-t}\left(1+\frac{t}{N-i}\right),\qquad
 R_i'=R_i B_i .
\]
These follow from the coefficient ratio. Write \(d_s=t v_s\) and
\(\sigma_s=-v_s'/v_s\). Starting at
\(v_1=N/[2(N+t)],\ \sigma_1=1/(N+t)\), use
\[
 v_{s+1}=v_s\frac{s-t}{s+2}\frac{N-s}{N-s+t},\qquad
 \sigma_{s+1}=\sigma_s+\frac1{s-t}+\frac1{N-s+t},\qquad
 d_s'=v_s(1-t\sigma_s).
\]
The program encloses \eqref{odd:weights} by intervals with endpoints in
\(2^{-42}\mathbb Z\). Each rational multiplication or reciprocal rounds
outwards by integer floor and ceiling. Positive divisors and the narrowing
of every computed endpoint to 64 bits are checked. If an enclosure
overlaps zero, both halves of the parameter interval are processed.
Across the 63 values of \(N\), 945 accepted intervals cover the full range;
the maximum bisection depth is 5. The smallest certified lower bounds in
\eqref{odd:finitecheck}, in units of \(2^{-42}\), are respectively \(139397152718\)
and \(404720690\).

The partners \(a(i)\) are distinct. Pairing the corresponding terms of
\(\partial_t(Q/(A p_N))=\sum_{i<N}w_i S_i\) gives
\[
 w_i(S_i+\tfrac45 S_{a(i)})+
       (w_{a(i)}-\tfrac45 w_i)S_{a(i)}>0 .
\]
All remaining indices are odd, including the single index for \(N=2\).
Equations \eqref{odd:pair} and \eqref{odd:finitecheck} thus prove strict increase
throughout the arc for every odd \(3\le n\le127\).

\section{Proof of the threshold and its asymptotic location}
\begin{proof}[Completion of the proof of Theorem~\ref{odd:thm}]
Divide \(Q\) by \(A^2t\rho\) for \(N\ge128\), and by \(A p_N\) for
\(2\le N\le126\). Both divisors are positive for \(0<t\le1/4\) and
their ratios to \(t\) tend to \(1\) at \(t=0\). At fixed \(n\),
\(c_1=-1+O(t)\) and \(c_j=t/[j(j-1)]+O(t^2)\) for \(2\le j\le n\).
Thus \(Q/t\to S_N\) uniformly. For even \(N\),
\[
 S_N(-1)=-\sum_{j=1}^{N/2}\frac1{2j(2j+1)}<0 .
\]
The minimum of the normalized polynomial on \([-1,-3/4]\) is continuous
and strictly increasing in \(t\). Indeed, for two distinct parameters
the positive pointwise difference has a positive minimum on that compact
arc. The minimum is negative at \(0\) and strictly positive at \(1/4\)
by \eqref{odd:cap}. Its unique zero defines \(t_n=\alpha_n-1\).
Equation \eqref{odd:cap} covers the rest of the boundary as well as all larger
parameters. The sign equivalence following \eqref{odd:ang} proves the theorem.
\end{proof}

\begin{corollary}
Along the odd integers,
\[
 (\alpha_n-1)\log n\ \longrightarrow\
 -\tfrac12\log(2\log2-1)=0.475577803\ldots .
\]
\end{corollary}
\begin{proof}
Fix \(s>0\) and take \(t=s/\log n\). The formula for \(\Lambda\) gives
\(\Lambda=2\log n+O(1)\) uniformly for \(0\le t\le1/4\), by comparison
with the harmonic sum. Hence \(\rho\to e^{-2s}\).
On the arc \(C\to C_\infty(0,u)\) uniformly by \eqref{odd:Cerr} and continuity
of \eqref{odd:limitC}. The table of bounds gives \(K=k+O(u)\) uniformly, with
real \(k\to1/2\) by the real-point estimate and \(b,y\to1\).
The minimum of \(C_\infty(0,u)\) is \(\log2-1/2\), attained at zero.
Also \(|\sin(nu)|\le n\sin u\) and
\(|\sin((n+t)u)-\sin(nu)|\le tu\).
In \eqref{odd:split}, multiplied by \(\rho\), the second term is therefore
bounded below by \(-\rho k(1+1.1t/n)+O(1/n)\), with the same limit at
\(u=0\); the last term tends uniformly to zero. It follows that
\[
 \min_{0\le u\le u_0}\frac{Q_{1+t,n}(-\cos u)}{A^2 t}
 \ \longrightarrow\ \log2-\tfrac12-\tfrac12 e^{-2s}.
\]
Testing \(s\) on either side of the unique zero of this limit and using
Theorem~\ref{odd:thm} gives the stated asymptotic.
\end{proof}

\begin{figure}[htbp]
\centering
\includegraphics[width=\linewidth]{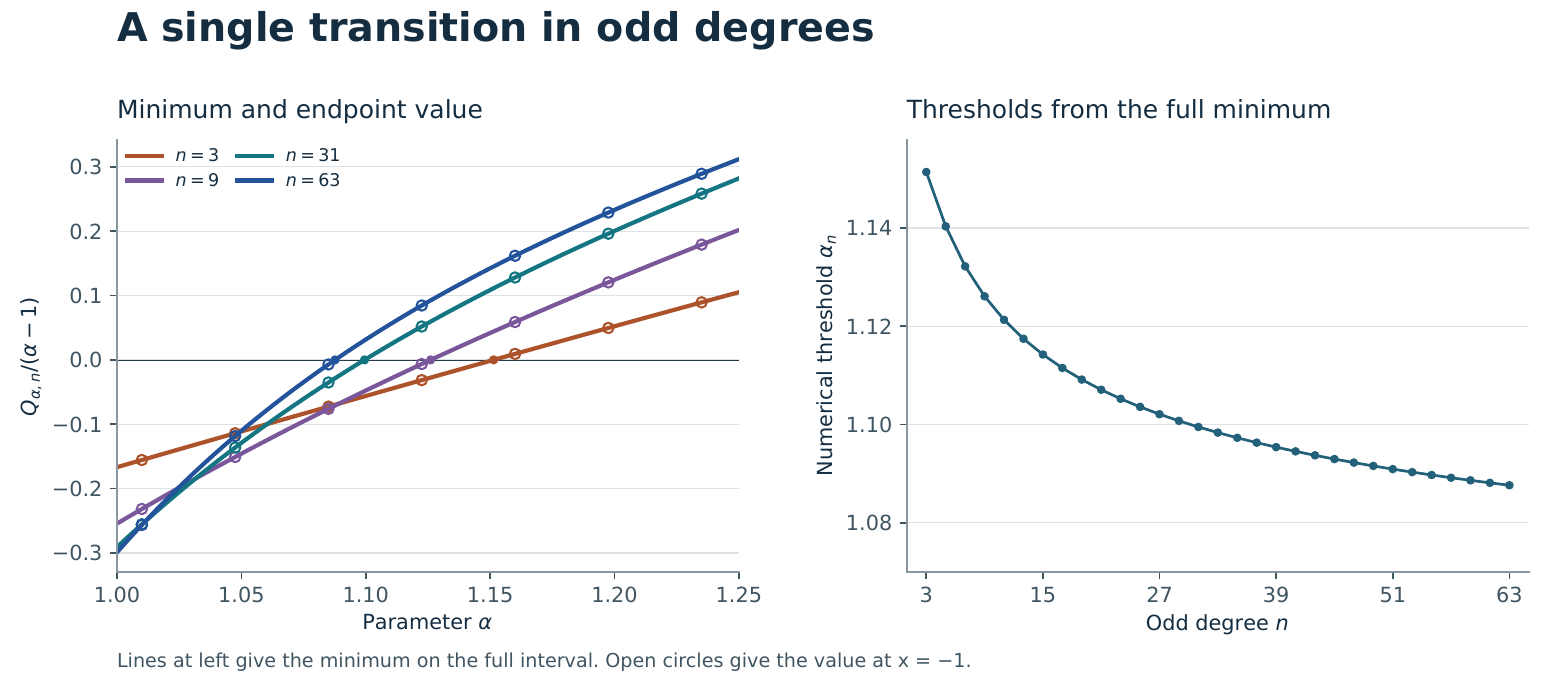}
\caption{Numerical evaluation of the threshold. In the left panel the curves
use the minimum of \(Q_{\alpha,n}/(\alpha-1)\) on \([-1,1]\), with the
continuous value at \(\alpha=1\). The open circles use \(x=-1\).
In the right panel each threshold is computed from the full minimum by
bisection with interpolation. Minima use both endpoints and all numerically
real critical points in \((-1,1)\) of the Chebyshev polynomial.
The endpoint and minimum give the same threshold in every odd degree
by Theorem~\ref{odd:endpoint-thm}.}
\end{figure}

\section{The endpoint equation for the sharp threshold}\label{odd:sec:endpoint}

\begin{theorem}\label{odd:endpoint-thm}
For every odd \(n\ge3\), \(\alpha_n\) is the unique root of
\(Q_{\alpha,n}(-1)=0\) in \(1<\alpha\le2\). At this root,
\[
 Q_{\alpha_n,n}(x)>0\quad(-1<x\le1),\qquad
 \partial_x Q_{\alpha_n,n}(-1)>0,\quad
 \left.\partial_\alpha Q_{\alpha,n}(-1)\right|_{\alpha=\alpha_n}>0 .
\]
In particular either of Problem 3.1(b,c) holds precisely when
\(Q_{\alpha,n}(-1)\ge0\), for \(1<\alpha\le2\).
\end{theorem}

The normalized value at \(x=-1\) increases strictly on \(0\le t\le1/4\)
with strictly positive derivative there. It is negative at \(t=0\) and
positive at \(t=1/4\), as shown in the proof of Theorem~\ref{odd:thm}.
Write \(t_e\) for its unique zero. Equation~\eqref{odd:cap} excludes further
zeros for \(t\ge1/4\). It suffices to show at \(t=t_e\) that
\(Q(-\cos u)>0\) whenever \(0<u\le u_0\). The strict parameter comparison
then identifies \(1+t_e=\alpha_n\), and also gives the stated positive
parameter derivative, since the normalizing factor is positive at \(t_e\).

\subsection{Ruling out an interior zero in all odd degrees starting at 129}

Use the notation of \eqref{odd:split} at \(t=t_e\) and let \(m=n+t\). Here
an argument \(u\) on \(K,H_j,y,b\) indicates evaluation at \(r=e^{-iu}\).
Set \(k=K(0)\) in this angular notation, and put
\[
 L(u)=\frac{K(u)-k}{\sin u},\qquad
 E(u)=\frac{\Ima(e^{-imu}L(u))}{n},\qquad
 J(u)=\frac{\Ima(H_1(u)\overline{H_2(u)})}{\sin u}.
\]
All apparent singularities at zero are removable. Multiplying
\eqref{odd:split} by \(\rho\) gives the real identity
\begin{equation}\label{odd:contact-split}
 D(u):=\frac{Q(-\cos u)}{A^2t}
 = C(u)-\rho k\,\sigma(u)+\rho E(u)-\frac{t\rho^2}{n^2}J(u),
 \qquad \sigma(u)=\frac{\sin(mu)}{n\sin u}.
\end{equation}
The terms \(C,E,J\) are even. In particular
\(K(-u)=\overline{K(u)}\) and \(L(-u)=-\overline{L(u)}\) for real \(u\).

For \(0\le s\le1\), the defining real integrals give \(b(0)\ge1\)
and \(h(s)\ge d\,2^{-1-t}\). By the bounds on \(y,H_2\) it follows that
\[
 k\ge d\,\frac{n}{n+t}\,2^{-1-t}-\frac{1.26}{n}>0.40.
\]
The table following \eqref{odd:major} and the product rule give
\(|K_u|\le1.6\) and \(|(H_1\overline{H_2})_u|\le2.5/n\).
At zero these imply \(|E(0)|\le1.6/n,\ |J(0)|\le2.5/n\).
Also \(C(0)>0.184\) by \eqref{odd:limitC} and \eqref{odd:Cerr}.
Using \(D(0)=0,\ \sigma(0)=m/n\), and \(0<\rho\le1\) in
\eqref{odd:contact-split} gives
\begin{equation}\label{odd:contact-amplitude}
 \rho k\ge\frac{0.184-1.6/n-0.625/n^3}{1+0.25/n}>0.17 .
\end{equation}

If \(mu\ge2\), then \(\sigma(u)/\sigma(0)\le1.1/(mu)\le0.55\).
Throughout the arc \(|E(u)|\le1.76/n,\ |J(u)|\le2.75/n\), by the same
first derivative bounds and \(u/\sin u\le1.1\). The integral in
\eqref{odd:limitC} is smallest at zero. Thus \eqref{odd:Cerr} implies
\[
 D(u)-D(0)\ge0.45\rho k-\frac{2.24}{N-2}
                    -\frac{3.52}{n}-\frac{1.375}{n^3}>0
\]
for \(n\ge129\), using \eqref{odd:contact-amplitude}.

For \(0<mu\le2\), put \(\operatorname{sinc} v=\sin(v)/v\) with
\(\operatorname{sinc}0=1\). The alternating Taylor bounds on \([0,2]\)
give \(\operatorname{sinc}u\ge1-u^2/6\) and
\(\operatorname{sinc}(mu)\le1-(mu)^2/6+(mu)^4/120
\le1-2(mu)^2/15\). Therefore
\begin{equation}\label{odd:contact-sinc}
 \sigma(0)-\sigma(u)
 =\frac mn\frac{\operatorname{sinc}u-\operatorname{sinc}(mu)}
                   {\operatorname{sinc}u}
 \ \ge\ 0.13\,n^2u^2 .
\end{equation}
We give bounds for the other second derivatives on this short interval.
Continue the angular variable to \(|u|\le1/2\). For \(0\le s\le1\),
\(|e^{-iu}|\le1.65\) and \(\Rea(se^{-iu})\ge0\). The beta integrals
are holomorphic there. Concavity, together with
\(\E(1/Y)=N/(N+t-1)\le N/(N-1)\), gives
\[
 |g(se^{-iu})|\le[1+1.65\,N/(N-1)]^{1/4}<1.29,\qquad
 |h(se^{-iu})|\le1 .
\]
The bound \(|1+se^{-iu}|\ge1\) and these integrable majorants also
justify the continuation. The defining integrals give
\(\lvert y_1\rvert\le2.13,\ \lvert b_1\rvert\le1.065,\ 
\lvert y\rvert\le1.533,\ \lvert b\rvert\le1.267\). Consequently
\(\lvert H_1\rvert\le1,\ \lvert H_2\rvert\le1/n,\ \lvert K\rvert<1.28\),
where the first two bounds use the integral weights of \(H_j\).
In the continued expressions conjugate factors \(b,y,H_2,b_1\) are
evaluated at \(-u\). For the numerator of \(C\) take
\(G=y_1-b_1+t y_1(u)b_1(-u)\), and for \(J\) take
\(G=H_1(u)H_2(-u)\). On the real interval the imaginary part of \(G\)
is \((G(u)-G(-u))/(2i)\), which continues holomorphically.
On \(|u|=1/2\) the sine series gives
\(|\sin u|\ge2|u|-\sinh|u|>0.478\).
Dividing on this circle, removing the singularity at zero and applying
the maximum modulus principle yields
\[
 |C|<7.9,\qquad |L|<5.1,\qquad |J|<2.1/n
 \qquad(|u|\le1/2).
\]
For example the respective numerator bounds are
\(2.13+1.065+0.25(2.13)(1.065)\), \(1.28+1.15\), and \(1/n\).
Cauchy's estimates with radius \(1/2-2/129>0.484\) give
\(\lvert C''\rvert<68,\ \lvert L'\rvert<11,\ \lvert L''\rvert<44,\ 
\lvert J''\rvert<19/n\) on \(0\le u\le2/m\). Hence
\[
 |E''|\le(5.1m^2+22m+44)/n<5.4n .
\]
The first derivatives of the even functions \(C,E,J\) vanish at zero.
Taylor's inequality in \eqref{odd:contact-split}, followed by
\eqref{odd:contact-sinc}, gives
\[
 \frac{D(u)-D(0)}{u^2}
 \ge 0.13\rho k n^2-34-2.7\rho n-\frac{19t\rho^2}{2n^3}>0.
\]
Indeed \(2.7\rho n<0.053\rho k n^2\) since \(k>0.40,\ n\ge129\),
and \(0.077(0.17)n^2>34.01\). Since \(1-\cos u\sim u^2/2\),
this proves \(\partial_xQ(-1)>0\) as well.

\subsection{Exact verification in the 63 smaller odd degrees}

Here \(3\le n\le127\) is odd. The parameter calculation
\eqref{odd:finitecheck} has already proved existence and uniqueness of
\(t_e\). The following second certificate proves, on a closed interval
of parameters containing \(t_e\), that
\begin{equation}\label{odd:contact-secant}
 \frac{Q_{1+t,n}(x)-Q_{1+t,n}(-1)}{t(x+1)}>0
 \qquad(-1\le x\le-3/4).
\end{equation}
At \(x=-1\) the left side denotes \(\partial_xQ_{1+t,n}(-1)/t\).

Write \(u_j=c_j/t\) for \(j\ge2\). These quantities come from the
coefficient ratio before \eqref{odd:ratio}, starting at
\(u_2=A(n-1)/(2(n-1+t))\). Define
\[
 \ell=\sum_{j=2}^n(-1)^ju_j,\quad
 M=-\sum_{j=2}^n(-1)^jju_j,\quad H=\sum_{j=2}^n(-1)^j j(j-1)u_j .
\]
The endpoint identity below in \eqref{odd:contact-moment} gives, also by
continuity at \(t=0\),
\[
 \frac{Q_{1+t,n}(-1)}t
 = A\sum_{j=2}^n(-1)^j(j-1)^2u_j
    +t\big\{\ell(H-M)-M^2\big\}.
\]
Starting with \([0,1/4]\), the program \texttt{verify\_endpoint.py}
performs 40 bisections using the sign of this expression. Every tested
sign is certified by an enclosure with endpoints in \(2^{-90}\mathbb Z\).
We obtain a bracket of width \(2^{-42}\) for \(t_e\) in each degree.

Over that entire bracket enclose the coefficients
\[
 a_k=\frac{k\beta_k}{t}
 = k\left(Au_{k+1}-t\sum_{j=2}^{n-k}u_j u_{j+k}\right).
\]
Choose integer centers \(m_k\) and radii \(e_k\) with
\(|2^{90}a_k-m_k|\le e_k\). Let \(P_m(x)=\sum m_kU_{k-1}(x)\).
Since
\[
 U_{k-1}(\cos\theta)=\sum_{j=0}^{k-1}\cos((k-1-2j)\theta),\qquad
 \|T'_h\|_{[-1,1]}\le h^2 ,
\]
one has \(\|U'_{k-1}\|\le\sum_{j=0}^{k-1}(k-1-2j)^2=k(k^2-1)/3\).
The mean value theorem now bounds the scaled left side of
\eqref{odd:contact-secant} from below by the explicit polynomial
\begin{equation}\label{odd:contact-minorant}
 \frac{P_m(x)-P_m(-1)}{1+x}-\sum_{k=1}^{n-1} e_k\,k(k^2-1)/3 .
\end{equation}

Set \(v=4(x+1)\), so \(0\le v\le1\). To expand \eqref{odd:contact-minorant}
use the identity
\[
 U_{k-1}(-1+y)=(-1)^{k-1}\sum_{j=0}^{k-1}(-2y)^j
                         \binom{k+j}{2j+1},
\]
which follows by expanding \(1/(1+2(1-y)s+s^2)\) in powers of \(y\)
and reading the coefficient of \(s^{k-1}\). If the resulting polynomial
is \(\sum_{j=0}^d b_jv^j\), \(d=n-3\), its Bernstein coefficients are
\(\sum_{j=0}^i b_j\binom{i}{j}/\binom{d}{j}\), \(0\le i\le d\).
This change of basis follows from the binomial theorem. Bernstein basis
functions are nonnegative and sum to one. Strictly positive coefficients
therefore certify strict positivity throughout an interval, endpoints
included. Where necessary, the program bisects the interval using the
de Casteljau midpoint recursion and checks both children. Common positive
denominators are cleared, so these sign tests use only integers.

The 63 root brackets are recorded in \texttt{endpoint\_brackets.csv}.
The Bernstein check covers the 63 angular-coordinate intervals in a total
of 141 accepted subintervals and reaches subdivision depth two. This
proves \eqref{odd:contact-secant}. Taking \(t=t_e\) and using \eqref{odd:cap}
proves Theorem~\ref{odd:endpoint-thm} in the remaining degrees.

\subsection{Computing the threshold without minimizing over an arc}

Set \(M_j=\sum_{l=1}^n l^j(-1)^l c_l\) for \(0\le j\le2\).
Expanding the correlations and using \(U_{k-1}(-1)=(-1)^{k-1}k\) gives
\begin{equation}\label{odd:contact-moment}
 Q_{\alpha,n}(-1)=M_0M_2-M_1^2
 = F(-1)\bigl(F''(-1)-F'(-1)\bigr)-F'(-1)^2 .
\end{equation}
Indeed the contribution of each pair \(p<q\) to \(M_0M_2-M_1^2\)
is \((q-p)^2(-1)^{p+q}c_pc_q\).
For \(h_n=(\alpha)_n/n!\) put
\[
 B_{j,n}(\alpha)=\sum_{l=1}^n l^j\binom{\alpha}{l}
                   \frac{(\alpha)_{n-l}}{(n-l)!}.
\]
The coefficient formula gives \(B_{j,n}=h_n M_j\). Hence \(\alpha_n\)
is the unique (and simple) root in \((1,5/4)\) of the polynomial
\[
 B_{0,n}(\alpha)B_{2,n}(\alpha)-B_{1,n}(\alpha)^2=0.
\]
For example, in degree three the endpoint expression is
\[
 Q_{\alpha,3}(-1)=
 \frac{6\alpha(\alpha-1)(4\alpha^2-2\alpha-3)}
      {(\alpha+1)^2(\alpha+2)^2},\qquad
 \alpha_3=\frac{1+\sqrt{13}}4 .
\]

\begin{figure}[!htbp]
\centering
\includegraphics[width=\linewidth]{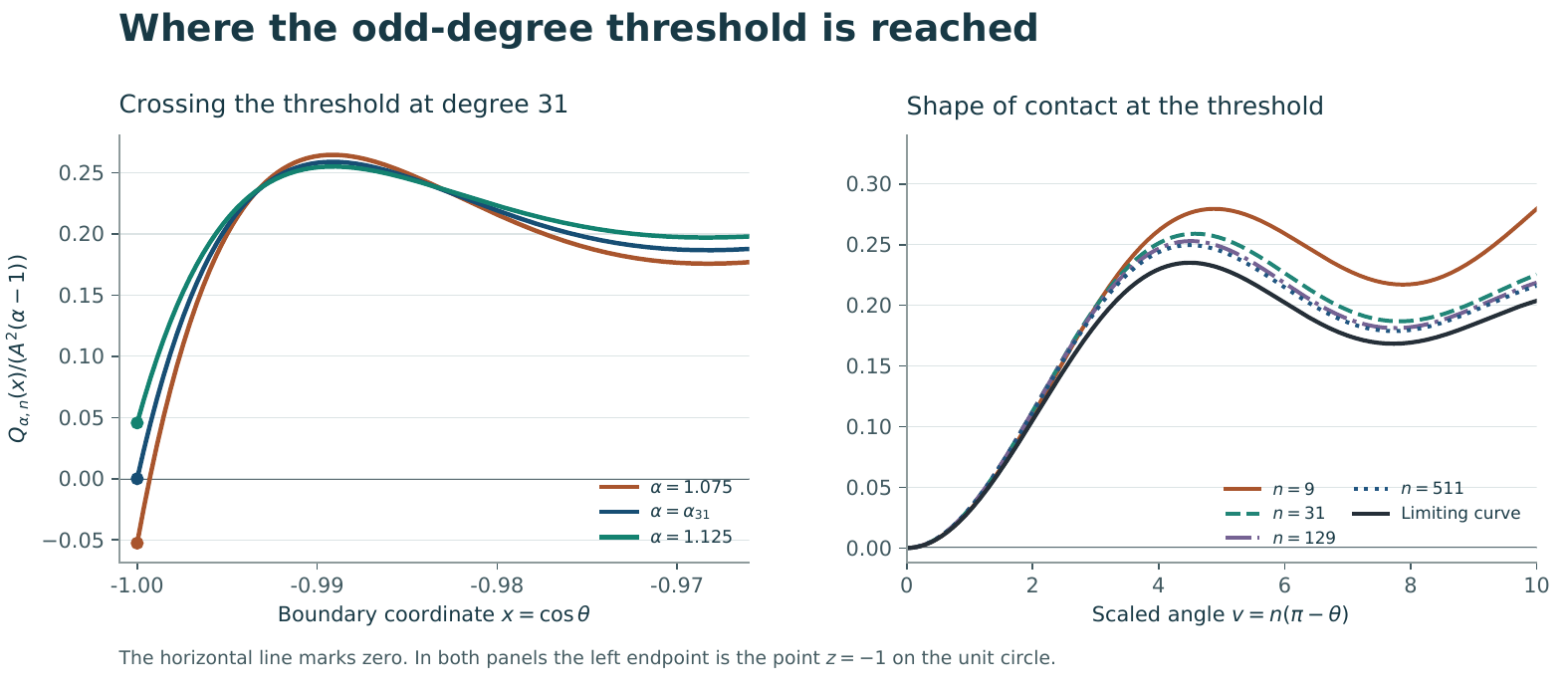}
\caption{Left, numerical boundary values below, at, and above
\(\alpha_{31}\) near \(x=-1\). Right, odd-degree profiles at their
thresholds plotted against \(v=n(\pi-\theta)\), with the limiting curve
of Corollary~\ref{odd:contact-profile}.}
\end{figure}

\begin{corollary}\label{odd:contact-profile}
Write \(C_*=\log2-1/2\) and \(A_n=n\alpha_n/(n+\alpha_n-1)\).
Along the odd integers, locally uniformly for \(v\ge0\),
\[
 \frac{Q_{\alpha_n,n}(-\cos(v/n))}{A_n^2(\alpha_n-1)}
  \ \longrightarrow\ C_*\left(1-\frac{\sin v}{v}\right),
\]
with value zero on the right at \(v=0\).
\end{corollary}
\begin{proof}
The asymptotic formula for \(\alpha_n\) above and
\(-\partial_t\log\rho=2\log n+O(1)\) imply \(\rho\to2C_*\).
The real-point estimates give \(k\to1/2\).
By \eqref{odd:Cerr} and continuity of \eqref{odd:limitC},
\(C(v/n)\to C_*\) uniformly on bounded \(v\)-intervals.
There \(\sigma(v/n)=(m/n)\operatorname{sinc}(mv/n)/
\operatorname{sinc}(v/n)\to\operatorname{sinc}v\).
The uniform bounds for \(E,J\) in \eqref{odd:contact-split} finish the proof.
\end{proof}

\section{Further questions}
The following stronger endpoint-minimum question is distinct from the threshold characterization and is not used in the proofs.
\begin{conjecture}[Odd-degree endpoint minimum]\label{conj:minimum}
For every odd integer $n\ge3$ and $1<\alpha\le2$,
\[
Q_{\alpha,n}(x)\ge Q_{\alpha,n}(-1)\qquad(-1\le x\le1).
\]
\end{conjecture}

The coefficient positivity question for $C_n$ in Proposition~\ref{prop:odd-normalization} also remains a separate algebraic question. The finite certificate confirms it for $3\le n\le129$.

\section{Graphical interpretation and reproducibility}

The figures in this section are evaluations of the finite polynomials, not
numerical proofs of the universal statements. They have three roles: to show
the behaviour described by the monotonicity theorem, to explain why a full
image plot can obscure a small symmetry defect, and to display the sign
violation and its persistence across a parameter interval.

\subsection{Boundary modulus curves}

\begin{figure}[!htbp]
\centering
\includegraphics[width=\textwidth]{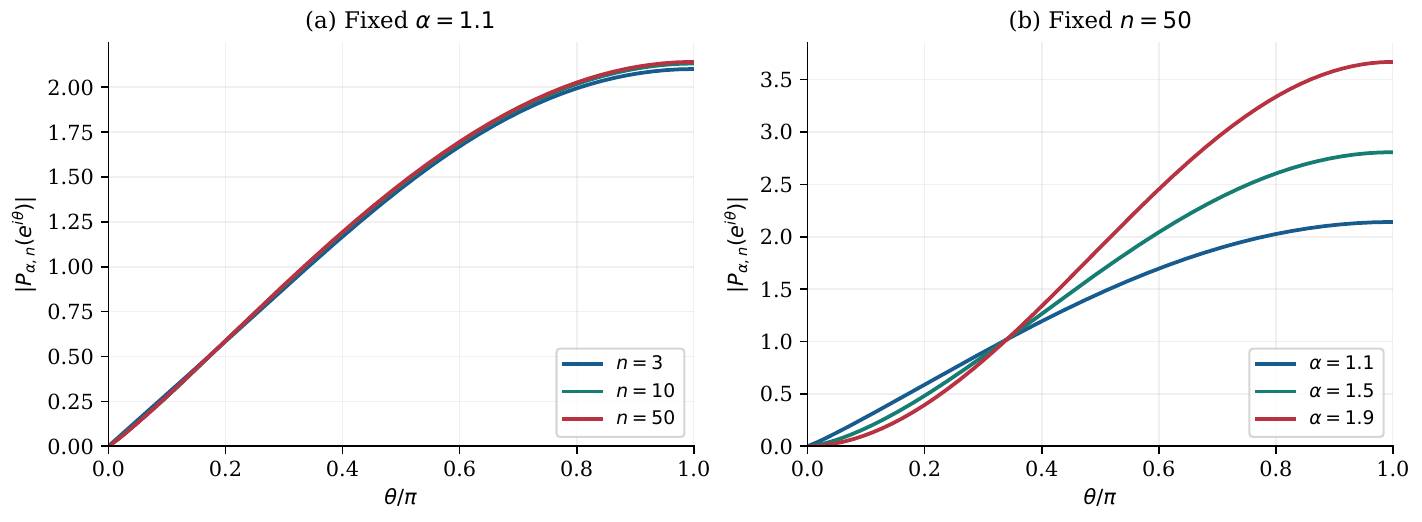}
\caption{Boundary-modulus evaluations of $P_{\alpha,n}$.
Left: degrees $n=3,10,50$ at $\alpha=1.1$.
Right: parameters $\alpha=1.1,1.5,1.9$ at $n=50$.
Each curve uses 2401 equally spaced angles on $[0,\pi]$.
Strict monotonicity for the full parameter range is proved in
Theorem~\ref{thm:monotone}.}\label{fig:monotone}
\end{figure}

Figure~\ref{fig:monotone} shows sampled curves for different degrees and
parameters. The universal reason for their increase is
\eqref{eq:derivative}, not the resolution of the plot. The lower bound
\eqref{eq:lowerbound} remains strictly positive at every interior angle,
including angles between sampled values.

\subsection{Image geometry and a magnified diagnostic}

\begin{figure}[!htbp]
\centering
\includegraphics[width=\textwidth]{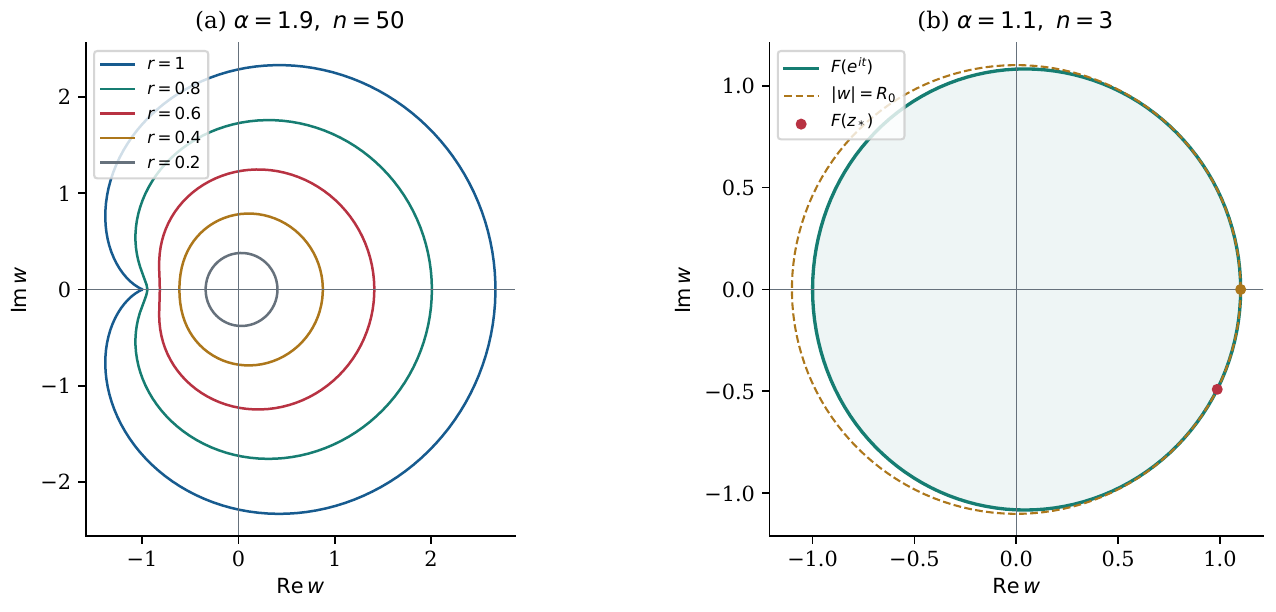}
\caption{Images of circles under $F=P_{\alpha,n}-1$.
Left: newly computed images at the illustrative parameters used in~\cite{ABS}.
Right: the cubic $\alpha=1.1$, $n=3$; the dashed reference circle has radius
$R_0=239/217$ and the marked point is $F(z_*)$ with
$z_*=-0.9+i\sqrt{19}/10$.
The shaded region is the cubic image domain. The small radial excess is
resolved quantitatively in Fig.~\ref{fig:counterexamples}(a).}
\label{fig:images}
\end{figure}

Figure~\ref{fig:images}(a) uses the same parameter pair and radii described
for Fig.~2 of~\cite{ABS}: $\alpha=1.9$, $n=50$, and
$r=1,0.8,0.6,0.4,0.2$. This is a newly computed illustration.
Part~(b) instead uses the cubic counterexample.
Its boundary is close to the reference circle in the region of interest, so
the failure is difficult to judge reliably from the full image alone.

\begin{figure}[!htbp]
\centering
\includegraphics[width=\textwidth]{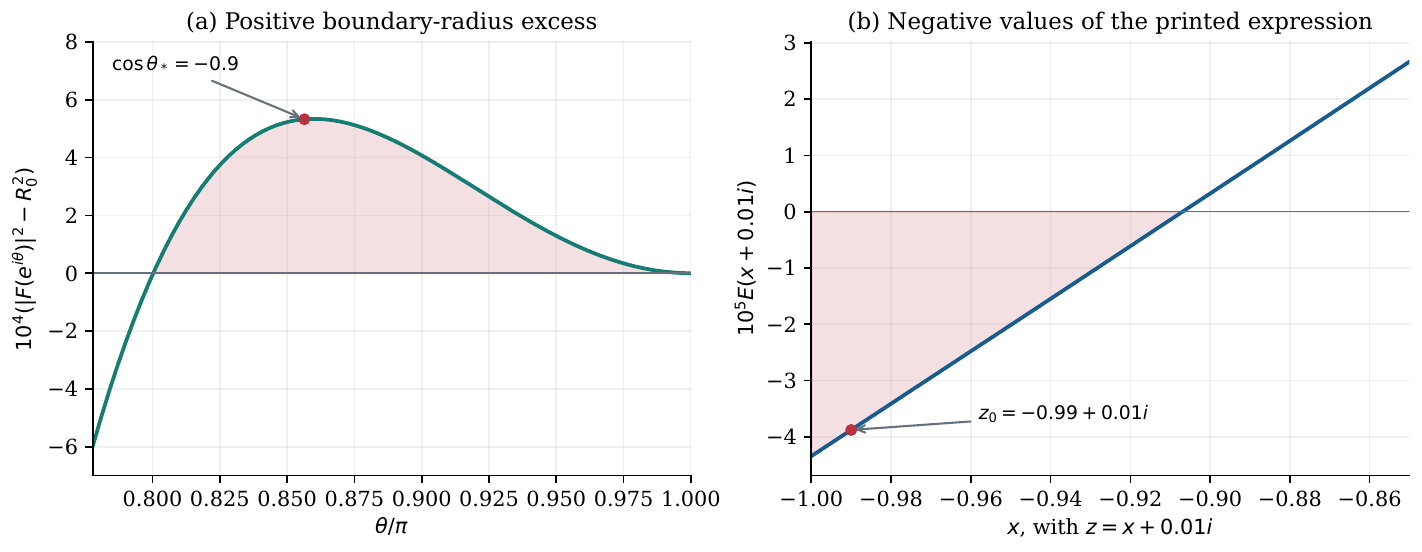}
\caption{Diagnostics for the exact cubic counterexamples.
Left: $10^4(|F(e^{i\theta})|^2-R_0^2)$; the marked positive excess equals
$627/(25\cdot217^2)$ before scaling.
Right: the expression $E(z)$ in \eqref{eq:printedC} along $z=x+0.01i$;
the ordinate is multiplied by $10^5$ and the negative region is shaded.
At $z_0=-0.99+0.01i$ its exact value is \eqref{eq:exactC}.
The scaling factors magnify small quantities and do not change their signs.}
\label{fig:counterexamples}
\end{figure}

The left panel of Fig.~\ref{fig:counterexamples} therefore plots the signed
radius-squared difference from \eqref{eq:boundaryexcess}.
Positive values locate boundary points beyond the largest positive real
boundary radius. The exact value \eqref{eq:excessexact} supplies the strict
inequality needed to pass from a boundary point to nearby interior points.
For the sign diagnostic in the right panel, we abbreviate
$E=E_{11/10,3}$.

\subsection{Persistence across a parameter interval}

\begin{figure}[!htbp]
\centering
\includegraphics[width=.85\textwidth]{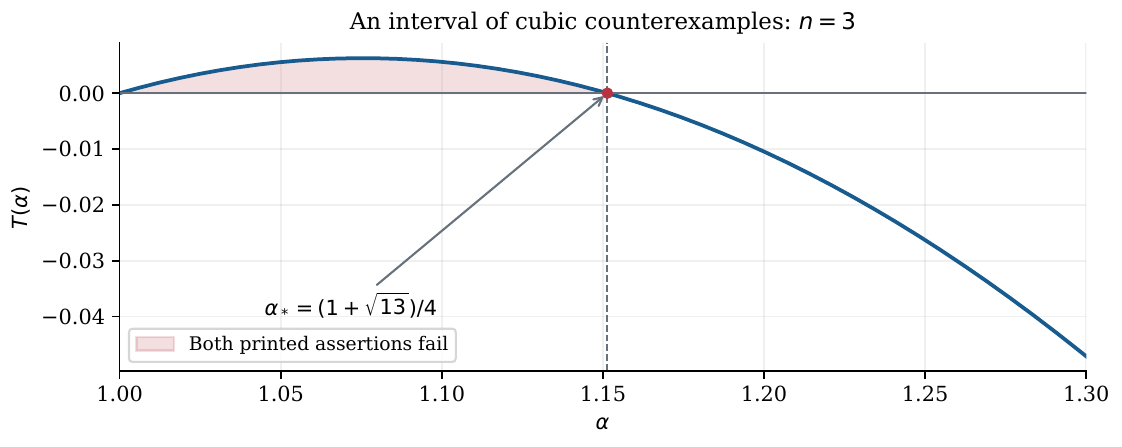}
\caption{The cubic obstruction $T(\alpha)$ on the displayed range
$1<\alpha\le1.3$. The shaded positive interval is
$1<\alpha<\alpha_*\approx1.151387819$, where both printed assertions fail.
The endpoint and sign criterion follow from the exact cubic calculation; the curve only illustrates them.}\label{fig:interval}
\end{figure}

Figure~\ref{fig:interval} illustrates the cubic obstruction $T$ defined in the
classification calculation above.
The zero at $\alpha_*=(1+\sqrt{13})/4$ is obtained algebraically.
The positive portion corresponds to the failure interval in
classification \eqref{eq:cubicclass}. The complete cubic classification is supplied by Theorem~\ref{thm:criterion}
and equation~\eqref{eq:cubicclass}; the plot is only an illustration.

\FloatBarrier

\subsection{General bounds and parity classification}
\begin{figure}[!htbp]
\centering
\includegraphics[width=\textwidth]{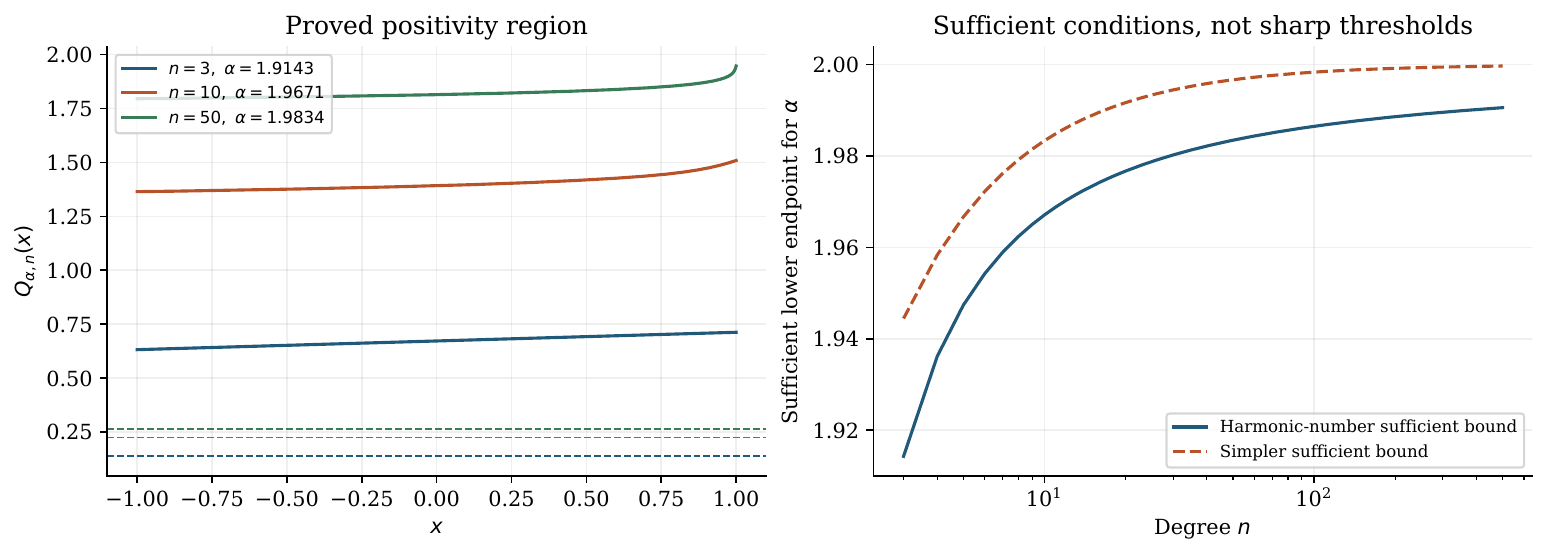}
\caption{Whole-interval positivity in the proved parameter region.
Left: $Q_{\alpha,n}(x)$ for $n=3,10,50$, with
$\alpha=2-[20(H_{n+1}-3/2)]^{-1}$. Dashed horizontal lines show the
corresponding rigorous lower bounds. Right: the sufficient lower endpoints
for $\alpha$ in Theorem~\ref{thm:explicit-range} and
Corollary~\ref{cor:simple-range}; these are not claimed to be sharp thresholds.}
\label{fig:newbound}
\end{figure}

\begin{figure}[!htbp]
\centering
\includegraphics[width=\textwidth]{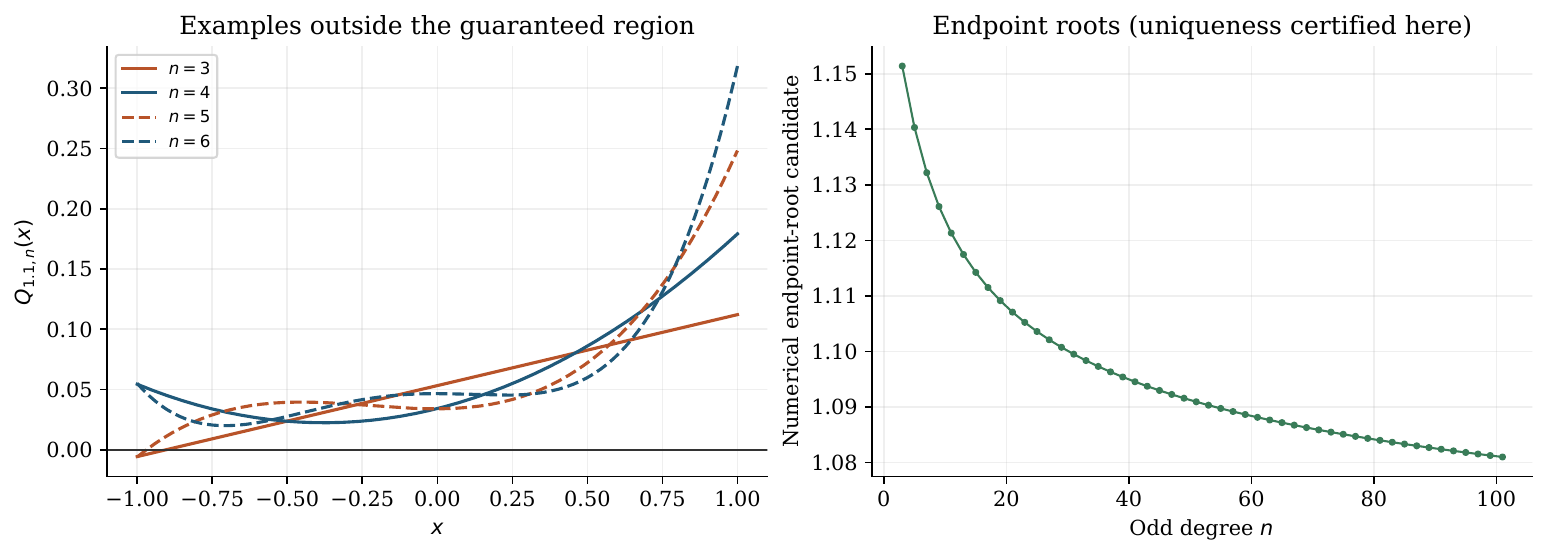}
\caption{Numerical illustrations of the parity classification.
Left: $Q_{1.1,n}$ for $n=3,4,5,6$, showing odd endpoint sign failures and
positive even examples. Right: numerical roots of $Q_{\alpha,n}(-1)=0$
for odd degrees $3\le n\le101$. The displayed values are numerical approximations. Uniqueness in these
degrees is proved separately by Proposition~\ref{prop:odd-finite}. The general threshold classification is given in Theorem~\ref{odd:thm}.}
\label{fig:conj-evidence}
\end{figure}

Figure~\ref{fig:newbound} illustrates Theorem~\ref{thm:explicit-range} at the
lower endpoint of its sufficient range. Figure~\ref{fig:conj-evidence}
compares even and odd degrees outside that guaranteed range and shows numerical
solutions of the odd endpoint equation. Sampling does not establish global minima or exclude narrow negative
intervals. Endpoint-root uniqueness for the displayed degrees is established
separately by the exact certificates in Proposition~\ref{prop:odd-finite}.

\FloatBarrier

\subsection{Computational protocol}

All plotted coefficients are generated from the finite recurrence
\[
 c_0=1,\qquad
 c_{j+1}=c_j\frac{(j-\alpha)(j-n)}{(j+1)(j+1-\alpha-n)}.
\]
Polynomial evaluation is performed by Horner's rule. No infinite-series
truncation, curve fitting, or numerical differentiation is used.
The boundary and sign-diagnostic curves use between 2001 and 3201 samples;
the exact sampling choices are retained in the accompanying figure script.
Vector PDF figures are supplied so that labels remain legible when resized.
The additional plots use the Chebyshev expansion of $Q$ and finite coefficient
recurrences; endpoint roots are bracketed numerically in $(1,1.3)$ with a
starting value $1+10^{-6}$. At $\alpha=1$ the endpoint is identically zero,
so the numerical root function is divided by $\alpha-1$.
The additional figure script records every plotted parameter and the
threshold table. AI assistance was used to draft and revise the computational
code. All figures are generated from the explicit finite polynomials using
the supplied Python scripts; no generative image model is used.
Numerical root-finding and sampling are not certified interval computations.

The supplementary verification script uses rational arithmetic for the
coefficient recurrence, the correlations, the correlation moment identity,
and the cubic sign violation. It checks 474 interior-parameter families
(degrees $2$--$80$ at six rational parameter values), giving 18486 exact
checks of \eqref{eq:recurrence}. Endpoint parameters are also checked for
degrees $1$--$80$. The two diagonal-excess formulas are checked as identities
in a formal polynomial ring, rather than by sampling parameters.
The extension script additionally checks the two-step barrier as a formal
rational-function identity and checks 294 exact rational parameter families
for the new endpoint formulas, signs, beta moments, and sufficient region.
These sampled checks are reproducibility aids; they do not establish
universal results. In contrast, the Bernstein and integer-coefficient
certificates in Section~\ref{sec:finite-class} and
Proposition~\ref{prop:odd-finite} certify complete polynomial identities
and coefficient signs for their explicitly finite sets of degrees.
The package supplies both their generators and the verification records.

\section{Discussion and conclusions}
The three assertions in Problem~3.1 have different outcomes. The boundary
modulus is strictly increasing in every degree. Closed-disk injectivity
and starlikeness of the translated map also hold throughout the stated
range. Circular symmetry and the printed imaginary-part inequality,
however, require an additional sign condition, expressed exactly by
$Q_{\alpha,n}\ge0$ on $[-1,1]$.

The distinction can be seen directly from differentiation. If
$J(z)={}_2F_1(1-\alpha,1-n;2-\alpha-n;z)$, then $P'=-AJ$ and
\begin{align*}
 \partial_\theta\log|P(re^{i\theta})|
 &=A\Imag\frac{zJ(z)}{P(z)},\\
 \partial_\theta\log|P(re^{i\theta})-1|
 &=A\Imag\frac{zJ(z)}{P(z)-1}.
\end{align*}
These identities are used only where their denominators are nonzero.
The expression in the printed part (c) is associated with the second
modulus. Its failure therefore does not contradict the first
monotonicity theorem. No assertion about the authors' intended denominator
is needed for this conclusion.

The complete low-degree classification is especially informative: degrees
two, four, six, eight and ten satisfy the mapping assertions for every
$1<\alpha\le2$, whereas degrees three, five, seven and nine have the
algebraic thresholds established above. In degrees up to five the
classification is elementary; the remaining finite classifications use
exact Bernstein certificates.
Every higher odd degree has a failure interval adjacent to $1$.
Theorem~\ref{thm:explicit-range} supplies a quantitative validity region
adjacent to $2$ in every degree. The endpoint $Q(-1)$ is strictly positive
in every even degree, but this endpoint result alone is not an interior
positivity theorem.
This establishes a genuine degree dependence, rather than a universal
failure or validity statement for the translated geometry.

The general parity results in Theorems~\ref{even:main} and \ref{odd:thm}, together with Theorem~\ref{odd:endpoint-thm}, give the sharp admissible parameter range. The finite certificates and the earlier sufficient bounds are retained as independent supporting results. No numerical absence of counterexamples is interpreted as a proof.

\subsection*{Funding}
No funding was received for this research.

\subsection*{Reproducibility}
The source package contains the finite-coefficient figure generator and
exact-arithmetic verification scripts. The figures are illustrative;
the proofs do not depend on sample density or numerical optimization.
The odd-degree interval programs, root brackets, and figure scripts are also supplied. No empirical dataset is used.

\subsection*{Declaration of generative AI and AI-assisted technologies}
During the development of this work, the author used AI for drafting and manuscript consolidation. The author has reviewed the content and takes full responsibility for the submitted work.

\end{document}